\documentclass[a4paper,12pt]{amsart}
\usepackage{pdfpages}
\usepackage{amsmath,amsfonts,cite,mathrsfs}
\usepackage{epsfig,verbatim}
\usepackage{subfigure,color}

\newcommand{\ft}{Fourier transform}

\newtheorem{tm}{Theorem}[section]    
\newtheorem{lem}[tm]{Lemma}
\newtheorem{prop}[tm]{Proposition}
\newtheorem{cor}[tm]{Corollary}
\newtheorem{rem}[tm]{Remark}

\theoremstyle{definition}
\newcommand{\beqa}{\begin{eqnarray*}}
\newcommand{\eeqa}{\end{eqnarray*}}

\DeclareMathOperator*{\supp}{supp}

\DeclareMathOperator*{\DSTFT}{STFT}

\newcommand{\field}[1]{\mathbb{#1}}
\newcommand{\bR}{\field{R}}        
\newcommand{\bZ}{\field{Z}}        
\def\cM{\mathcal{ M}}

\def\cC{\mathcal{ C}}

\def\cO{\mathcal{ O}}

\def\<{\left<}
\def\>{\right>}

\def\inv{^{-1}}

\def\mv1{M_v^1}

\renewcommand{\epsilon}{\varepsilon}
\renewcommand{\phi}{\varphi}

\usepackage[a4paper,left=3cm,right=3cm,top=3cm,bottom=3cm]{geometry}

\usepackage{url}
\usepackage{enumitem}
\usepackage{amssymb}

\newcommand{\ch}[1]{}

\newcommand{\N}{\ensuremath{\mathbb{N}}}

\newcommand{\Z}{\ensuremath{\mathbb{Z}}}

\newcommand{\C}{\ensuremath{\mathbb{C}}}

\DeclareMathOperator{\Tail}{Tail}
\usepackage{booktabs}
\usepackage[]{mdframed}
\title[Uniform Error Bounds for the STFT]{Uniform Error Bounds for Finite Discrete Short-Time Fourier Transform Computations}

\author{Martin Ehler}
\address{Faculty of Mathematics, 
University of Vienna, 
Oskar-Morgenstern-Platz 1, 
A-1090 Vienna, Austria} 
\email{martin.ehler@univie.ac.at}
\author{Karlheinz Gr\"ochenig}
\address{Faculty of Mathematics, 
University of Vienna, 
Oskar-Morgenstern-Platz 1, 
A-1090 Vienna, Austria} 
\email{karlheinz.groechenig@univie.ac.at}
\author{Andreas Klotz}\address{Acoustics Research Institute, Austrian Academy of Sciences, Dominikanerbastei 16, A-1010 Vienna, Austria} \email{andreas.klotz@oeaw.ac.at}

\usepackage{booktabs}
\usepackage{amsopn}

\begin{document}

\thanks{A.\ K.\ is supported by the FWF project DISCO
  (PAT4780023). For open access purposes, the 
  author has applied a CC BY public copyright license to any author
  accepted manuscript version arising from this submission.}
\keywords{
Discrete Fourier transform, short-time Fourier transform, FFT, Wiener
amalgam space}

\subjclass[2020]{
65T05, 42A38, 94A12, 43A15}
\maketitle

\begin{abstract}
We derive uniform error bounds for  the approximation  of the
short-time Fourier transform from finitely many samples. The estimates depend quantitatively on
the discretization parameters, are robust against noise, and show that
noncompactly supported windows are not inherently disadvantaged in
comparison to compactly supported windows. The analysis relies on a
Nyquist principle for the discrete Fourier transform that estimates
errors by Wiener amalgam tails at the Nyquist threshold in frequency
and an  analogous quantity in time. 
\end{abstract}

\section{Introduction}
The short-time Fourier transform (STFT) is among the most widely used
computational transforms in science and engineering
\cite{Daubechies90,GroechenigBook,qian1996joint,Oezhan} and has become
an invaluable tool in speech, communication, and audio analysis \cite{Oezhan,Smith,Quatieri}. 
  While the Fourier transform 
$\widehat{f}(\xi) = (\mathcal{F}f)(\xi)=\int_{-\infty}^{\infty} f(t)\, e^{-2\pi\mathrm{i}\xi t}\, \mathrm{d}t$ 
measures the global frequency content of the signal $f$, the STFT provides
frequency information localized in time.  
After choosing a window function $\varphi$, the STFT is obtained by multiplying the translated signal $f_x(t):=f(t+x)$, for $x\in\mathbb{R}$, by the window $\varphi$ and then taking the Fourier transform\footnote[4]{We use the phase-locked convention of the STFT common in digital signal processing. Analogous error estimates hold for versions more widely used in harmonic analysis, cf.~Section \ref{sec:num precise}.},
\begin{equation} \label{eq:stftdef}
\mathcal{V}_\varphi f (x,\xi) :=\widehat{f_x\,\varphi}\,(\xi)= \int_{-\infty}^\infty f(t+x) \varphi(t) e^{-2\pi\mathrm{i} \xi t} \,\mathrm{d} t.
\end{equation}
Thus, the STFT of $f$ depends on the window $\varphi$ and is a function of two arguments $x$ and $\xi$, showing the frequency content $\xi$ of the signal $f$ at time $x$. 

While the mathematical theory of the STFT has been extensively
developed over several decades \cite{feichtinger-strohmer98,advances03,GroechenigBook}, its numerical
computation is rarely analyzed quantitatively. Gabor coefficients
for instance, are lattice samples of the STFT, but existing work
primarily studies frame-theoretic signal reconstruction and discrete
signal
models~\cite{Janssen1,JanssenSondergaard,Sondergaard3,Kaiblinger1,Strohmer1,Strohmer2}. Numerical
algorithms and efficient implementations of the STFT were studied
early, e.g., in \cite{ltfat,Strohmer1}, but the underlying signal model is
based on finite cyclic groups and does not address many signals ocurring in practice. 
What is missing is not STFT theory itself, but
the  analysis  of the  
numerical errors when the  STFT is approximated  from finitely many
samples of a nonperiodic function $f$ on $\bR $ that does not exhibit any decay. 
We note that this problem is neither  covered by  frame-theoretic discretizations within time-frequency
 analysis nor by   purely discrete signal models. 
Perhaps surprisingly, the related  error analysis in the context of
numerical computations  appears to be largely absent from the literature. 

The motivation for this paper is the question: \emph{How  accurately can the
STFT  be approximated 
using
finitely many samples of a continuous function?} 
 This places the problem in the numerical analysis of continuous
 transforms implemented from finite data. 

In this context,  the recent rigorous numerical analysis of Fourier
transform computations from finitely many samples by the FFT (the fast Fourier transform)  in
\cite{EhlerGrochenigKlotz},  also \cite{Briggs,Epstein,Stenger}
becomes relevant, because  the  computation of a STFT amounts to the 
computations of several  Fourier transforms $\widehat{f _x \varphi }$
with a  localization parameter $x$.  
These results show that the  error of an STFT
computation  will depend both on the decay of $f_x\,\varphi$ and on
the decay of $\widehat{f_x\,\varphi}$. However, the STFT setting is
more delicate since the localization parameter $x$ and the window
$\varphi$ introduce additional  dependencies, and errors
are caused by  truncation and aliasing of both $f$ and
$\phi $. The derivation of   error estimates
 for the STFT is therefore  nontrivial and requires a careful
 analysis. 

Our  analysis builds upon modifications of the error estimates for the
Fourier transform in \cite{EhlerGrochenigKlotz}. 
While \cite{EhlerGrochenigKlotz} primarily covers  an averaged
\(\ell^2\)-error, we will study pointwise  worst case errors. We
mention that  uniform error  estimates for the Fourier transform were already touched  in
the qualitative convergence analysis in~\cite[Proof of Proposition
6.1]{EhlerGrochenigKlotz} and analyzed in more detail in \cite{Potts 1}. We will briefly revisit the Fourier
transform and formulate  uniform
error estimates  in the form of a Nyquist principle for the discrete
Fourier transform (see Section~\ref{sec:Fourier}).  

The STFT error is then defined as the supremum of the Fourier errors for the localized function $f_x \varphi$. 
Thus, the proof of error estimates  for the STFT  proceeds in three steps: 
\begin{itemize}
\item[(i)] isolate uniform Fourier approximation estimates from \cite{EhlerGrochenigKlotz};
\item[(ii)] apply them to $g=f_x\,\varphi$;
\item[(iii)] estimate  tails of $g$ and $\widehat g$ in terms of $f$,
  $\widehat f$, $\varphi$, and $\widehat\varphi$.   
\end{itemize}

Our main technical tool are appropriate  norms to measure 
  the decay of functions. These measures come in the form of Wiener
  amalgam spaces~\cite{Feichtinger00, Fournier, Heil}. Although they are very useful in sampling theory and
  discretization procedures, they are not (yet) standard in numerical
  analysis. The use of amalgam spaces may be considered  one of the
   conceptual contributions of our work.

The  difficulty  specific to the STFT  is the derivation of  error estimates that are uniform in the
shift parameter \(x\) and that separate {contributions}
of the signal $f$ from {contributions}
of the  window $\varphi$.  
We start with samples $f(jh+x)\varphi(jh)$, where $h>0$ is the  step
size in time, $N$ is the length of the FFT, and
$j\in\{-\frac{N}{2},\ldots,\frac{N}{2}-1\}\subseteq \Z$. Under the
assumption that $\hat f, \phi , \hat \phi $ decay polynomially, 
a typical error  estimate takes the form
\begin{equation} \label{eq:int3}
\mathrm{STFT \,\,Error}\le c_1 (hN)^{-a} + c_2 h^b\, .
\end{equation}
Here   \(a,b,c_1,c_2>0\) are parameters that depend on the decay and
the smoothness of the signal $f$ and the window $\varphi$ to be  made
explicit later.  Thus, the error decreases at specific rates as the step size $h$ is reduced or the FFT length $N$ is increased. Several variants of such estimates are proved.

\smallskip
The novelty lies in turning the Fourier approximation  from
\cite{EhlerGrochenigKlotz} (and \cite{Potts 1}) into a quantitative
uniform error analysis for the finite STFT computation. The
contributions cover several aspects:

\begin{enumerate}[label=(\arabic*)]
\item the 
numerical analysis of STFT computations  by deriving uniform  error bounds for
FFT-based  computations from finitely many samples,

\item the
stability of the computation with respect to noise,  

\item practical  accuracy-versus-cost rules for choosing $h$, $N$, and the
window $\varphi$, and

\item new insights about the efficient choice of the window $\varphi$ in
digital signal processing.

\end{enumerate}

In signal processing the choice of a good window is highly relevant,
since it determines the resolution of the STFT $\mathcal{V}_\varphi f$ and the spectrogram $|\mathcal{V}_\varphi f|^2$.
One chooses invariably a compactly supported window, 
but  one rarely, if ever,  uses  
the Gaussian window $\varphi(t)=e^{-\pi t^2}$ in practical
implementations,  despite its
overwhelming theoretical importance.  Its noncompact
support seems to create a natural tension with  finite numerical
practice, and common wisdom says that
 numerical approximations of windows without compact support suffer
 from truncation and aliasing  errors. 
We will address  this gap and  indeed identify regimes in which a 
Gaussian window can yield smaller errors than the standard  windows
with  compact support.

\subsubsection*{Outline} 
Section \ref{sec:main} states the main error estimates  for general
Wiener amalgam tails and norms. These are then   specialized to
user-friendly, concrete estimates  in Section
\ref{sec:weights window}.
Section \ref{sec:window} offers more explicit error estimates for
compactly supported windows and for the Gaussian window and compares
their theoretical performance.  
Section \ref{sec:numerics} contains numerical experiments
that qualitatively confirm the theoretical estimates. In particular,
we exhibit  situations in which Gaussian windows can outperform the standard
windows   with  compact support. Noisy samples are discussed in Section
\ref{sec:noise 00}. Section \ref{sec:Fourier} states the Nyquist
principle for the discrete Fourier transform.  Section
\ref{sec:WA} contains  the proofs of the error estimates and several
tail estimates.  Brief conclusions are provided in Section
\ref{sec:concl}. 

\vspace{2mm}

\textbf{Acknowledgement.}
An early variant   of some of these results was announced  in
\cite{DEGK25}.  Our  paper focuses on a complete  error analysis of
the uniform error, the analysis of tails with respect to  
Wiener amalgam norms, the influence of  noise, and complements the
original remarks with detailed  numerical experiments.

Tail estimates for the Fourier transform similar to the results in
 Section~\ref{sec:Fourier}   were obtained independently
 by Potts and Tasche \cite{Potts 1}. Their work came to our attention
 only after the initial drafts  of this manuscript had been completed. 

 \vspace{2mm}
 
\textbf{AI-Statement.} The research and the first drafts were
 completed before the advent of AI tools, and we  claim full
 responsibility for both content and final formulations.

\section{Setup. General error estimates}
\label{sec:main}
\subsection{Precise numerical setting}\label{sec:num precise}

To compute the STFT from discrete samples, we choose a 
step size $h>0$ and discretize the variable $x$ (``time'') by $h\Z\subseteq\mathbb{R}$.  
We then truncate $\Z $ to a finite  index set 
\begin{equation*}
[N]:=\{ -\tfrac{N}{2},\dots, 0,\dots ,\tfrac{N}{2}-1\}\subseteq\Z,
\end{equation*}
where $N\in 2\N$ will be  the length of the discrete Fourier transform
(DFT). Discretization and truncation  lead to the approximation
\begin{align*}
\mathcal{V}_\varphi f (x,\xi) & \,\approx \, h \sum_{j\in\Z} f(jh+x)\varphi(jh) e^{-2\pi\mathrm{i} jh\xi} \, \approx\, h \sum_{j\in [N]} f(jh+x)\varphi(jh) e^{-2\pi\mathrm{i} jh\xi}.
\end{align*}
For frequencies $\xi$ below the Nyquist frequency\footnote{The
  Whittaker-Kotelnikov-Shannon 
  sampling theorem says that $f\in L^2(\mathbb{R})$ satisfying
  $\supp\widehat{f}\subseteq [-\frac{1}{2h},\frac{1}{2h}]$ is uniquely
  determined by its samples on $h\Z$ \cite{TascheBook}, and $1/(2h)$
  is called the Nyquist frequency or Nyquist threshold.}  $1/(2h)$ 
we define the STFT approximation error for $x\in\mathbb{R}$ by
\begin{equation}\label{eq:error def-xx}
E^N_h(\mathcal{V}_\varphi;f)(x) := \sup_{\xi\in
  [-\frac{1}{2h},\frac{1}{2h})}\Big| \mathcal{V}_\varphi f (x,\xi) - h
\sum_{j\in[N]} f(jh+x)\varphi(jh) e^{-2\pi\mathrm{i}jh\xi}  \Big| \, ,
\end{equation}
and (with slight abuse of notation) the \emph{uniform error} by 
\begin{equation}\label{eq:error def}
E^N_h(\mathcal{V}_\varphi;f):= \sup_{x\in\mathbb{R}}
E^N_h(\mathcal{V}_\varphi;f)(x) =  \sup_{x\in\mathbb{R}}  \sup_{\xi\in [-\frac{1}{2h},\frac{1}{2h})}\Big| \mathcal{V}_\varphi f (x,\xi) - h \sum_{j\in[N]} f(jh+x)\varphi(jh) e^{-2\pi\mathrm{i}jh\xi}  \Big|.
\end{equation}
We will always assume that the positive quantities  $h$, $\eta$, and
$N \in 2 \N$  satisfy the \emph{compatibility condition}
\begin{equation}\label{eq:hetaN}
h \eta N= 1 \, .
\end{equation}

The parameter $h$ is the mesh size for the discretization of the
integral, 
whereas $\eta $ refers to the discretization
of the frequency variable. The integer $N$ is the length of the DFT. 

If we set $\xi = k\eta $ in \eqref{eq:error def},  we obtain  $jh k \eta = \frac{k j}{N}$, so
that the evaluation at these distinct frequencies 
leads
to the approximation 
\begin{equation*}
\mathcal{V}_\varphi f (x,k\eta)  \approx h \sum_{j\in[N]} f(jh+x)\varphi(jh) e^{-2\pi\mathrm{i} \frac{kj}{N}}.
\end{equation*}
For $k\in [N]$, this  is a multiple of  the discrete Fourier transform (DFT) $\mathcal{F}_N:\C^N\to\C^N$, 
\begin{equation*}
\mathcal{F}_N (y_j)_{j\in[N]} =\Big(\sum_{j\in[N]} y_j e^{-2\pi\mathrm{i} \frac{kj}{N}}\Big)_{k\in[N]}
\end{equation*} 
applied to the sampling vector $(y_j)_{j\in[N]}\in\C^N$  given by
$y_j=f(jh+x)\varphi(jh)$, $j\in[N]$, so that 
\begin{equation}\label{eq:via DFT}
\big(\mathcal{V}_\varphi f (x,k\eta) \big)_{k\in[N]} \approx h\,\mathcal{F}_N (y_j)_{j\in[N]}.
\end{equation}
Since  we  consider uniform error estimates,  the DFT differs by a
factor  $\sqrt N$ from the normalization  of the DFT
in~\cite{EhlerGrochenigKlotz}, where averaged $\ell^2$-norms are
considered. 

Thus the approximation of the STFT of $f$ at time $x$ and the discrete
set of frequencies 
$\{k\eta : k\in [N]\}$,  amounts to a discrete \ft\  of length
$N$. Numerically the DFT  is efficiently computed by the FFT-algorithm
in $\mathcal{O}(N\log N)$ operations. For efficient evaluation at general frequencies $\xi\in
[-\frac{1}{2h},\frac{1}{2h})$, 
 one may use the nonequispaced FFT \cite{Potts 0,Keiner 2}. 
We continue with a few practical remarks.
\begin{rem}
  Standard references in harmonic analysis \cite{GroechenigBook}
  define the STFT by
  $$
    \widetilde{\mathcal{V}}_\varphi f (x,\xi) =
  \int_{-\infty}^\infty f(t) \varphi(t-x) e^{-2\pi\mathrm{i} \xi t}
  \,\mathrm{d} t = e^{-2\pi\mathrm{i}x\xi}\, \mathcal{V}_\varphi f (x,\xi)\,.
  $$

 The moduli of ${\mathcal{V}}_\varphi$ and  $\widetilde{\mathcal{V}}_\varphi$  (their \emph{spectrograms}) coincide.
 Our choice is compatible with engineering practice. 
\end{rem}

\begin{rem}[FFT length]
The  common choice for the length of the FFT
is a power of $2$.  If \(N=2^n\),
\(h=2^{-p}\), and \(\eta=2^{-q}\), with \(p,q\ge1\) and \(p+q=n\), then
\(h\eta N=1\) and
\begin{equation}\label{eq:2half cond}
    \tfrac1 {2 h},\,\tfrac 1 {2 \eta}\in\mathbb N .
  \end{equation}
We impose \eqref{eq:2half cond} throughout in the theorems for
notational convenience\footnote{Without these assumptions, the
  formulas  remain valid, but  require numerous floor and ceiling
  functions which would  distract  from their otherwise clean form. In the
  analysis of Section \ref{sec:weights window} and the  numerical experiments (Section \ref{sec:numerics}), however, we do not enforce these conditions strictly.}.
\end{rem}

\subsection{Error estimates by Wiener amalgam tails}
The Wiener amalgam space $W(\mathcal{C}, \ell^1)$ \cite{Feichtinger2,Fournier} consists of all continuous functions $f:\mathbb{R}\to\mathbb{C}$, whose norm 
$$
\|f\|_{W(\mathcal{C},\ell^1)} := \sum_{l\in\mathbb{Z}} \sup_{t\in [l,l+1)} |f(t)|
$$
is finite. The Wiener amalgam tail of $f\in W(\mathcal{C},\ell^1)$ at 
$L\in 2\N$ is
\begin{equation*}
\Tail(f,L):=\sum_{l\in\Z\setminus[L]} \sup_{t\in[l,l+1)}|f(t)|.
\end{equation*}
While the norm records local suprema on shifted unit intervals and sums them globally, 
the tail gives a worst case estimate of the part of a function outside 
a finite observation interval.

We estimate the error $E^N_h(\mathcal{V}_\varphi;f)$ in \eqref{eq:error def} by Wiener amalgam tails. 
Under the compatibility conditions $h\eta N=1$
and $1/h,1/\eta\in 2\mathbb N$,
the Nyquist principle for the DFT as stated in Theorem
\ref{tm:Nyquist} yields a first error estimate of the form  
\begin{equation} \label{eq:nyq_preview}
E^N_h(\mathcal{V}_\varphi;f)(x) \leq  \big(\ch{h}
\Tail(f_x\,\varphi,\tfrac{1}{\eta}) +
\Tail(\widehat{f_x\,\varphi},\tfrac{1}{h})\big) \, . 
\end{equation}
The uniform error $E^N_h(\mathcal{V}_\varphi;f) $ is then obtained by taking supremum over $x$ on both
sides. To estimate tails of $f_x\,\varphi$ and $\widehat{f_x\,\varphi}$ by
separate tails of the signal $f$ and the window $\varphi$, we seek to
impose minimal assumptions on $f$ and  allow stronger assumptions on
$\varphi$. This appears natural since the window is chosen in advance
by the user, whereas we might not have any  control of the signal. Thus, decay
assumptions are asymmetric: $\varphi$ must have genuine decay, while
$f$ need only be bounded to ensure decay of $f_x\varphi$. On the
Fourier side, however, the assumptions are more symmetric:   the
smoothness of 
$f_x\,\varphi$ and hence the decay of
$\widehat{f_x\,\varphi}$  depend equally on the smoothness of both $f$ and $\varphi$. 

Our abstract main result provides a uniform error estimate by means of
the tails of $\hat f, \phi $, and $\hat \phi $. 

\begin{tm}[STFT tail estimates]\label{tm:tails only000}
  Let $1/h\in 4\mathbb N$ and $1/\eta\in2\N$.
  If $\varphi,\, \widehat{\varphi},\,\widehat{f}\in W(\mathcal{C},\ell^1)$, then 
\begin{align*}
E^N_h(\mathcal{V}_\varphi;f)
 \le
\ch h \|f\|_\infty \Tail(\varphi,\tfrac{1}{\eta})  &+   2  \|\widehat{f}\|_{W(\mathcal{C},\ell^1)} \Tail(\widehat{\varphi},\tfrac{1}{2h} -2)\\
&  + 2  \|\widehat{\varphi}\|_{W(\mathcal{C},\ell^1)}\Tail(\widehat{f},\tfrac{1}{2h}) .
\end{align*}
\end{tm}
The proof will be given  in Section~\ref{sec:tailsproof}.

\begin{rem}
(i)  Under the conditions of the theorem  the  tails of $\varphi$,
  $\widehat{\varphi}$, and $\widehat{f}$ tend to zero for $N\to \infty$ and $h,\eta\to 0$. Stronger decay
  assumptions on $\varphi$, $\widehat{\varphi}$, and $\widehat{f}$
  will  lead to faster and  explicit quantitative  decay rates. The tails of $\widehat{\varphi}$ and $\widehat{f}$ are evaluated at comparable thresholds of order $1/(2h)$. The slower-decaying tail typically dominates; when their decay rates are comparable, both contribute at the same order.

(ii)  The requirement $\widehat f\in W(\mathcal C,\ell^1)\subseteq
  L^1(\bR )$ implies that $f\in \mathcal{C}_0(\bR )$, i.e., $f$ is continuous and
  vanishes at infinity. This assumption  can be relaxed further to
  include bounded functions, such as periodic and almost periodic
  functions.
  In fact, the more general versions of our results in Section~\ref{sec:WA} only require $\widehat f$ to be a Borel measure with suitable decay. 
  This extension is relevant for bounded functions that do not decay at infinity.
\end{rem}

\subsection{Estimates by Wiener amalgam norms}
To quantify the decay of the  tails, we introduce weighted Wiener amalgam spaces. 

We assume throughout that a \emph{weight} is a function
$v:\mathbb{R}\to [1,\infty)$ that is \emph{monotone}, meaning $ 1\leq
v(r) \leq v(s)$  for $|r| \leq |s|$, \emph{symmetric}, $v(-x)=v(x)$,
\emph{normalized} as  $v(0)=1$, and \emph{unbounded}, so that  $\lim_{x \to \infty} v(x) =\infty$.\\

The weighted  Wiener amalgam space $W(\mathcal{C}, \ell^1_v)$ consists of all continuous functions $g$ such that
$$
\|g\|_{W(\mathcal{C},\ell^1_v)} = \sum_{l\in\mathbb{Z}} \sup_{t\in [l,l+1)} |g(t)|\, v(l)
$$
is finite. The membership in a weighted amalgam space implies
automatically a convenient tail estimate. Indeed,  if $g\in
W(\mathcal{C},\ell^1_v)$, then its tail is bounded by 
\begin{equation}\label{eq:tail by WA}
\Tail(g,L)
\leq \frac{1}{v(L/2)}\sum\limits_{l\in\Z\setminus[L]}\,\sup\limits_{t\in[l,l+1)}|g(t)| v(l)
\leq  {\|g\|_{W(\mathcal{C},\ell^1_v)}} \frac 1 {v(L/2)}.
\end{equation}
In particular $\Tail(g,L)=o\big(1/v(L/2)\big)$.

We use this inequality to convert the tail bounds in Theorem \ref{tm:tails only000} into weighted Wiener amalgam norms.  \begin{cor}\label{thm:general_stft_weighted_tails}
If $\varphi\in W(\mathcal{C},\ell^1_v)$, $\widehat{\varphi}\in W(\mathcal{C},\ell^1_w)$, and $\widehat{f}\in W(\mathcal{C},\ell^1_w)$ for weights  $v$ and $w$, 
and $1/h\in 4\mathbb N$ with $1/\eta\in 2\N$,
then 
  $$
E^N_h(\mathcal{V}_\varphi;f)
\le
\ch h \|f\|_\infty \,\|\varphi\|_{W(\mathcal{C},\ell^1_v)}  \frac 1 {v(\frac{1}{2\eta})}
+
4\, \|\widehat f\|_{W(\mathcal{C},\ell^1_w)}
      \|\widehat\varphi\|_{W(\mathcal{C},\ell^1_w)} \frac 1 {w\big(\frac{1}{4 h}-1\big)} \,.
    $$
\end{cor}   
\subsection{Special weights and windows. Balancing the error contributions}\label{sec:weights window}
We specialize the  estimate of Corollary
\ref{thm:general_stft_weighted_tails} to specific weights and obtain
simple and transparent error estimates. 

\subsection*{Polynomial weights} For the polynomial weights
$v(r)=(1+|r|)^a$ and $w(r) = (1+|r|)^b$ with  $a>0, b>0$, we find
$$
v\big(\tfrac{1}{2\eta }\big)^{-1} \leq (2\eta )^a \qquad \text{ and }
\qquad w\big(\tfrac{1}{4\eta }-1 \big)^{-1} = (4h)^b \, .
$$
Consequently,  Corollary \ref{thm:general_stft_weighted_tails} yields the error 
\begin{align*}
E^N_h(\mathcal{V}_\varphi;f)
  \, \leq \, c_1
  \eta^a\, + c_2\,h^b,
\end{align*}
where $c_1= 2^a  \|\varphi\|_{W(\mathcal{C},\ell^1_v)} \, \|f\|_\infty$ and
$c_2  = 4^{b+1}
\|\widehat{f}\|_{W(\mathcal{C},\ell^1_w)}\,\|\widehat{\varphi}\|_{W(\mathcal{C},\ell^1_w)}$.
This is the precise statement of the announcement~\eqref{eq:int3} in the introduction.

The error depends on  the time-frequency step sizes $h$ and $\eta$. 
The smallest error is achieved, when the two contributions are
balanced, so that  $c_1
\eta^a= c_2
\,h^b$. Taking into consideration the relation $h\eta N=1$, this
yields the asymptotically optimal sampling rate 
\begin{equation}\label{eq:h and eta choices}
  h_{\mathop{opt}} = 
  \big(\tfrac{c_1}{c_2}\big)^{\frac{1}{a+b}} N^{-\frac{a}{a+b}}\, ,
  \end{equation}
for which the error is  $$
E^N_{h_{\mathop{opt}}}(\mathcal{V}_\varphi;f) \leq 2
c_1^{\frac{b}{a+b}} c_2^{\frac{a}{a+b}} N^{-\frac{a b}{a+b}} \, .
$$
Since the complexity of the FFT is $\mathcal{O}(N \log N)$, the
balancing rule \eqref{eq:h and eta choices} yields an explicit
accuracy-versus-cost trade-off for finite STFT computation. It
describes how the temporal sampling  parameter $h$ and the frequency
resolution $\eta $ should be chosen to minimize the error for 
a fixed FFT  budget of  $N$ samples. 

\subsection*{Mixed weights} For  weights $v(r)=e^{\alpha|r|^a}$ and $w(r)=(1+|r|)^b$ with $a,\alpha,b>0$, we obtain
\begin{align}\label{eq:new01}
E^N_h(\mathcal{V}_\varphi;f)
\, \leq \,c_1
e^{-\alpha (2\eta)^{-a}}\, + \,c_2h^b,
\end{align}
where $c_1=\ch h \|\varphi\|_{W(\mathcal{C},\ell^1_v)} \,
\|f\|_\infty$ and $c_2=4^{b+1}  \|\widehat{f}\|_{W(\mathcal{C},\ell^1_w)}\,\|\widehat{\varphi}\|_{W(\mathcal{C},\ell^1_w)}$.
Choose $\eta=1/(hN)$ sufficiently small, so that the term \(e^{-\alpha(2\eta)^{-a}}\) is negligible relative to \((2h)^b\). The estimate \eqref{eq:new01} provides guidance on when this term becomes relevant to the error.

\subsection*{Exponential weights}  Now let 
$v(r)=e^{\alpha|r|^a}$ and $w(r)=e^{\beta |r|^b}$ with 
$a,\alpha,b,\beta>0$ be weights of exponential type. 
 For $h<1/8$ we obtain 
$w\big(\frac{1}{4h}-1\big) = e^{\beta (\frac{1}{4h}-1)^{b}}\geq
e^{\frac \beta 2 (4h)^{-b}}$. 
Substituting this estimate in
Corollary~\ref{thm:general_stft_weighted_tails} yields the estimate 
\begin{align*}
E^N_h(\mathcal{V}_\varphi;f)
\, \leq \, c_1\label{sec:special}
e^{-\alpha (2\eta)^{-a}}\, +\, c_2
  e^{-\beta (4h)^{-b}/2}\, ,
\end{align*}
where $c_1=\ch h \|\varphi\|_{W(\mathcal{C},\ell^1_v)} \, \|f\|_\infty$ and
$c_2=4 \|\widehat{f}\|_{W(\mathcal{C},\ell^1_w)}\,\|\widehat{\varphi}\|_{W(\mathcal{C},\ell^1_w)}$. 
Balancing the exponents leads to
$\alpha (2\eta)^{-a} = \beta (4h)^{-b}/2$, so that with $h\eta N=1$
the 
optimal spacing is 
\begin{equation}\label{eq:h and eta exponential}
h_{\mathop{opt}} =
2^{\frac{a-2b+1}{a+b}}\big(\tfrac{\beta}{\alpha}\big)^{\frac{1}{a+b}}
N^{-\frac{a}{a+b}} \, .
\end{equation}
The asymptotic decay of the error as a function of the number of
samples $N$ is of the order 
$$
E^N_{h_{\mathop{opt}}}(\mathcal{V}_\varphi;f) \leq C_1 e^{-C_2
  N^{\frac{ab}{a+b}}} \, .
$$
For $a=b=1$ (exponential decay of $\hat f,\phi , \hat \phi $, i.e.,
analyticity) one obtains root-exponential decay of order $\cO (e^{-C_2
  \sqrt{N}})$. 
For other parameters $a,b$ the analysis  may be  of limited use as it  comes with a caveat: according to an uncertainty principle there are non-zero windows satisfying
$\phi \in W(\cC , \ell ^1_v)$, $\hat \phi \in W(\cC , \ell ^1_w)$ only
when $1/a+1/b\geq  1$~\cite[IV.9]{gelfand-vilenkin}.

\subsection{Discussion and remarks}\label{sec:discu} 
We emphasize a few important  aspects of the general formulation of
Theorem~\ref{tm:tails only000} and Corollary~\ref{thm:general_stft_weighted_tails}. 
\begin{enumerate}[label=(\roman*)]
\item As $h$ and $\eta $ tend to zero, likewise 
  $1/v(\frac{1}{2\eta})$ and $1/w(\frac{1}{2h})$ tend to zero, the
  weights serve to quantify the asymptotic rate of convergence. The
  specific  weights in Section \ref{sec:weights window} 
  yield  practical bounds with explicit constants.
  
\item  Fourier decay can be viewed as a smoothness condition or
  regularity. If $w(r)=(1+|r|)^m$ for some $m\in\mathbb N$, then
  $\widehat f\in W(\mathcal C,\ell^1_w)$ implies that $\xi \mapsto \xi
  ^l \hat f (\xi )  $ is in $L^1(\mathbb{R})$ for $l\leq m$,  and, by taking the
  inverse \ft ,  we see that  $f$ possesses
  $m$ derivatives in $\mathcal C_0 (\mathbb R)$, the space of continuous
  functions vanishing at infinity. 

  Conversely, if the derivatives $f^{(l)}\in L^1(\mathbb{R})$ for
  $l=0,\ldots, m$, then it follows that \linebreak $\sup_{\xi\in\mathbb{R}}|\widehat{f}(\xi)|w(\xi) <\infty$. 

\item    
 The pointwise  product $f_x\varphi$  inherits
its  smoothness  from  the  factor with the smaller smoothness. Hence,
the weight $w$ must be  chosen according to the weaker decay of
$\widehat{\varphi}$ and $\widehat{f}$. 

 \item The assumption $\hat f\in W(\cC , \ell ^1)$ implies that $f\in
   \mathcal C_0(\bR )$ and does not cover functions that are only
   bounded. With some more technical arguments, we will  treat bounded
   functions in  Section \ref{sec:WA}. In this case  $\widehat{f}$ is
   not required to be a function,  but may  be a Borel measure in a
   suitable amalgam space. 

\item In digital signal processing, $h$ is typically determined by the acquisition
  procedure, so only the number of samples $N$ and the window
  $\varphi$ can be varied. Their choice is guided by  the tail and
  norm estimates in Theorem \ref{tm:tails only000} and Corollary~\ref{thm:general_stft_weighted_tails}.

\item We strongly emphasize that the weights in Theorem \ref{tm:tails
    only000} and its consequences only need to be monotone, 
  symmetric, and unbounded. This class includes superexponential
  weights of the form $e^{\alpha |r|^a}$ for $a>1$. This is a very
  useful feature that is not considered in the standard theory of amalgam
  spaces~\cite{Feichtinger00,Heil}. 
\end{enumerate}

\subsection{Submultiplicative weights}
\label{sec:results}
In the theory of amalgam spaces and their properties one always 
imposes the submultiplicativity of the weight, i.e., $v(r+s) \leq
v(r)v(s), r,s \in \bR $. Submultiplicativity implies that the spaces 
$W(\mathcal{C} , \ell ^1_v)$ are convolution algebras in the sense that $f,
g\in W(\mathcal{C} , \ell ^1_v)$ implies that $f \ast g \in W(\mathcal{C} , \ell
^1_v)$. See~\cite{Feichtinger00} for the full theory.

If we impose the additional condition that the weight $w$ measuring
the Fourier decay is submultiplicative, then the error estimate can be
improved slightly as follows.

\begin{tm}[STFT norm estimates]\label{tm:1}
   Let $1/h,1/\eta\in 2\N$. 
  If $\varphi\in W(\mathcal{C},\ell^1_v)$, $\widehat{\varphi}\in W(\mathcal{C},\ell^1_w)$, and $\widehat{f}\in W(\mathcal{C},\ell^1_w)$
for a submultiplicative weight $w$, then 
\begin{align*}
E^N_h(\mathcal{V}_\varphi;f)
\, \leq \,
  \ch h \|f\|_\infty \,\|\varphi\|_{W(\mathcal{C},\ell^1_v)} \frac{1}{v(\frac{1}{2\eta})} + \|\widehat{f}\|_{W(\mathcal{C},\ell^1_w)}\,\|\widehat{\varphi}\|_{W(\mathcal{C},\ell^1_w)}\frac{1+ w(1)}{w(\frac{1}{2h})}\,.
\end{align*}
\end{tm}

We note that the submultiplicativity improves the asymptotic rate of Corollary \ref{thm:general_stft_weighted_tails} from
$w\big(\frac{1}{4 h}-1\big)\inv $ to
$w\big(\tfrac{1}{2 h}\big)$. This is no improvement for
polynomial weights, but it is an improvement for genuine (sub-)
exponential weights $e^{\alpha |r|^a}$ for $0<a\leq 1$. Since a 
submultiplicative weight grows at most exponentially,
Theorem~\ref{tm:1} excludes faster growing weights.

\section{The choice of the   window}\label{sec:window}

\subsection{Gaussian window}
The explicit formula for the Gaussian window $\varphi(t) = e^{-\pi t^2}$
allows more detailed statements. Theorem \ref{tm:tails only000} implies the following 
 estimates.   

\begin{cor}\label{cor:Gaussian}
  Let $1/h,1/\eta\in 2\N$.
  Suppose that $\varphi(t)=e^{-\pi t^2}$ is the Gaussian window and that the weight $w$ is
  submultiplicative. If $\widehat{f}\in W(\mathcal{C},\ell^1_w)$, then 
\begin{equation*}
E^N_h(\mathcal{V}_\varphi;f)\leq 3\,e^{-\pi(2\eta)^{-2}}
\,\|f\|_\infty +{2(1+w(1))^2  \,e^{\frac{(\log
      w(1))^2}{4\pi}}}\,\|\widehat{f}\|_{W(\mathcal{C},\ell^1_w)}
\frac{1}{w(\tfrac{1}{2h})}. 
\end{equation*}
\end{cor}
The statement will follow from Lemma \ref{lem:gaussian-tail-norm} in
Section~\ref{sec:WA} that contains all the proofs.

This estimate informs the choice of the sampling parameters $h$, $N$,
and $\eta$. If we select $\eta$ such that $e^{-\pi(2\eta)^{-2}}$ is
sufficiently small, say, smaller than machine precision, then
$w(\tfrac{1}{2h})$ controls the practical decay rate. 
\subsection{Compactly supported windows} \label{sec:compact}
Compactly supported windows are a natural choice because they are more
compatible with finite
computations.  The truncation error can often be
eliminated. Specifically, if 
the continuous window function $\varphi$ has compact support
$\supp \varphi = \supp f_x \varphi 
\subseteq[-\frac{1 }{2 \eta},\frac{1}{2 \eta}]$,  
then
$\Tail ( f_x \varphi , \frac{1}{\eta}) = 0$
and the estimate of the  approximation error (\ref{eq:nyq_preview})
depends only on $h$. Compact support of $\varphi$ removes the
truncation  term in Theorem \ref{tm:tails only000}. For example we
obtain the following error estimate. 

\begin{figure}
\centering
\subfigure[$\varphi_G$, $\varphi_{H,3}$, $\varphi_{B,3}$]{\includegraphics[width=.4\textwidth]{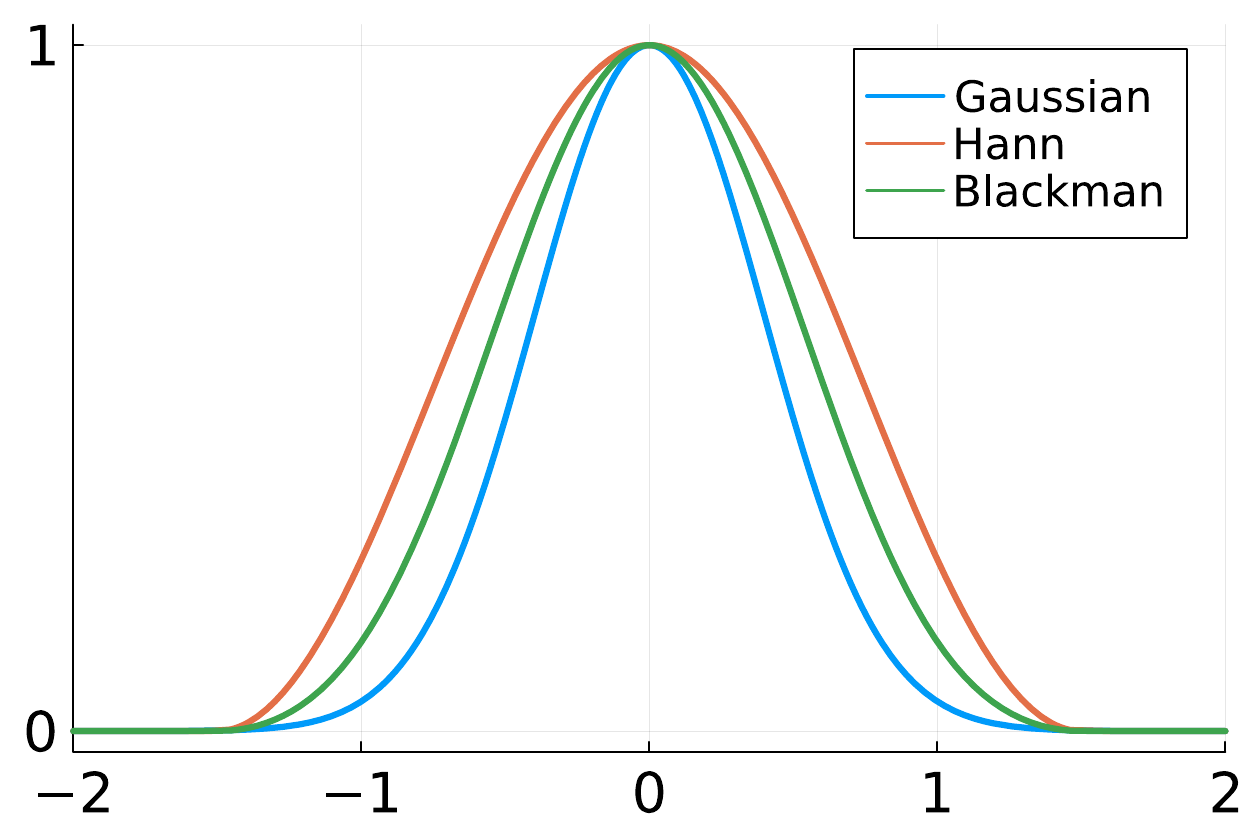}}
\subfigure[$ |\widehat{\varphi_{G}}|$, $ |\widehat{\varphi_{H,3}}|$, $|\widehat{\varphi_{B,3}}|$]{\includegraphics[width=.4\textwidth]{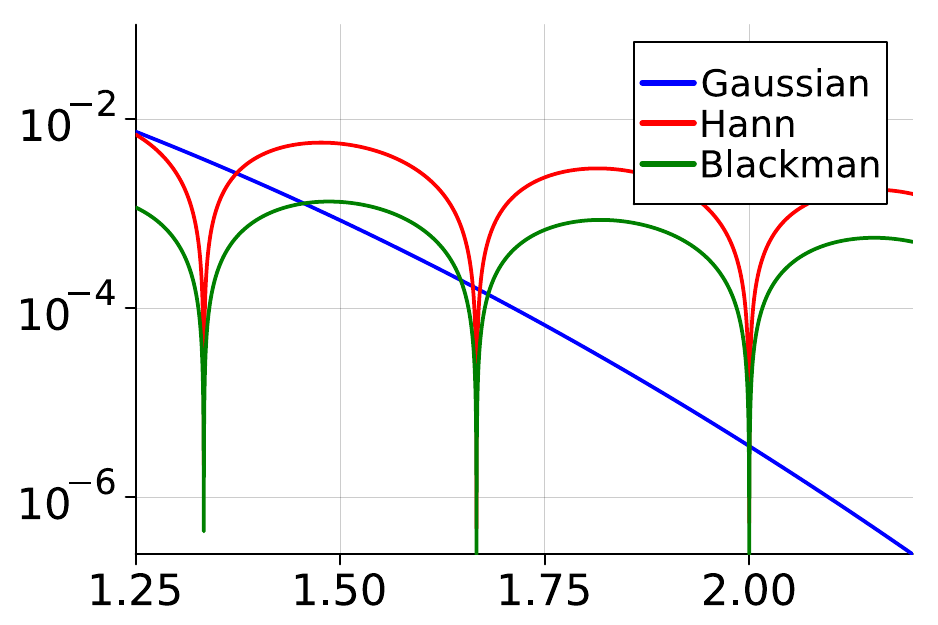} \label{fig:sidelobes}}
\caption{Hann and Blackman windows for $u=3$ are supported on $[-\frac{3}{2},\frac{3}{2}]$. Both Fourier transforms have significant sidelobes, whereas the Gaussian has none.}\label{fig:111}
\end{figure}

\begin{cor}\label{compwin}
Assume that $\supp \varphi 
\subseteq[-\frac{1 }{2 \eta},\frac{1}{2 \eta}]$ and  the weight is
polynomial $w(r)=(1+|r|)^b$. Then the 
error is  bounded by 
\begin{equation}\label{eq:est b low key}
E^N_h(\mathcal{V}_\varphi;f)
\,\leq \,  
2h^b\, 4^{b+1}\,\|\widehat{f}\|_{W(\mathcal{C},\ell^1_{w})}\|\widehat{\varphi}\|_{W(\mathcal{C},\ell^1_{w})}.
\end{equation}
\end{cor}
Widely used compactly supported window functions include the Hann
window and the (approximate) Blackman window \cite{harris},
\begin{align*}
\varphi_{H,u}(t) &={\bf 1}_{[-\frac{u}{2},\frac{u}{2}]}(t)\, (1+\cos(2\pi \tfrac{t}{u}))/2,\\
\varphi_{B,u}(t)& = {\bf 1}_{[-\frac{u}{2},\frac{u}{2}]}(t)\,\left(\tfrac{21}{50}+\tfrac{25}{50}\cos(2\pi \tfrac{t}{u})+\tfrac{4}{50}\cos(4\pi\tfrac{t}{u})\right),
\end{align*}
where $u>0$ is the  length of the window, see Figure~\ref{fig:111}.  Their
Fourier transforms belong to the  Wiener amalgam spaces
$W(\mathcal{C},\ell^1_{w_b})$ with $w_b(r)=(1+|r|)^b$ for  
$b<2$. Therefore the  error estimate \eqref{eq:est b low key} 
saturates at $h^2$ for the Hann and Blackman windows. For smooth 
signals, the slower-decaying 
sidelobes of Hann- or Blackman-type windows (see Fig.~\ref{fig:sidelobes}) may dominate the
error. Consequently,  to achieve a
prescribed accuracy one may have to choose $h$ very small and $N$
correspondingly large.

By contrast, the error estimate for the Gaussian window depends also
on the smoothness of $f$ via the weight $w$,  therefore faster decay of
$\hat f$, e.g., polynomial of  order  $b\geq 2$ or exponential
decay, leads  to significantly better error estimates than for the Hann
window or the Hamming window.

We conclude with the insight that the standard  windows  with compact
support are not automatically optimal  for finite FFT-based STFT computations.

\section{Numerical experiments}\label{sec:numerics}
In this section we discuss  computational aspects   and present the
results of numerical simulations of the STFT with a Gaussian window
and with the Hann window.

\subsection{The STFT algorithm}\label{sec:stftalg}
So far we have discussed the approximation of the STFT $V_\phi f(x,\xi
)$ at a single instant $x$ and estimated the error. The actual task,
however, is to approximate the STFT on a two-dimensional grid in $x$
and $\xi $ from samples of $f$. For this we have to compute multiple
FFTs.  This requires the introduction of an additional parameter $H>0$,
the hop size. 

\vspace{3mm}

\begin{mdframed}
We compute the discrete  STFT 
as follows:
  \begin{itemize}
  \item Input: Samples  $\bigl(f(jh)\bigr)_{j\in [N_0]}\in \C^{N_0}$
    of a continuous function $f$.
  \item Fix a  hop size $H\in\N$  and  computed the STFT at $M$ shifts
    \(x_l= hHl , l \in  [M]\).  The samples in the
    \(l\)-th windowed segment are $f(jh+hHl)\varphi(jh)$, $j\in[N]$, and the overlap $O=N-H$ is the number of samples shared by two consecutive windowed segments.
  \item For each fixed shift \(x_l=hHl\), apply the \(N\)-point FFT to
    the vector $$\bigl(f(jh+x_l)\varphi(jh)\bigr)_{j\in[N]}$$
 to obtain  an approximation of  \(\bigl(\mathcal{V}_\varphi
 f(x_l,k\eta)\bigr)_{k\in[N]}\).
\item Output:  The  (finite) discrete
  STFT with $M$ shifts and hop size~$H$ is therefore 
    \begin{equation}\label{eq:DSTFT}
      \DSTFT{\!}^{N,M}_{h,H}(\varphi;f)=\Big(h\sum_{j\in[N]} f(jh+hH l)\varphi(jh) e^{-2\pi\mathrm{i} \frac{kj}{N}}\Big)_{\substack{l\in[M]\\k\in[N]}}\,.
    \end{equation}
It   is computed by \(M\) FFTs of length \(N\), so that the overall complexity is $\mathcal{O}(M N \log N).$
  \end{itemize}
\end{mdframed}

\vspace{4mm}

In the subsequent simulations we chose $M=N$ for convenience and
assume $N_0 = M H + N - H$. The FFT is taken from the Julia package FFTW.jl that provides a binding to the C library FFTW \cite{FFT0}.

The pointwise error between the correct STFT and its numerical
approximation on the  grid $(hHl, \frac{jk}{hN}), l\in [M], k\in [N]$ is therefore given by 
\begin{equation}\label{eq:STFT error for ex}
  \max_{l\in[M]} \,\max_{k\in[N]} \Big| \big(\mathcal{V}_\varphi f (x_l,k\eta)\big)_{\substack{l\in[M]\\ k\in[N]}}   - \DSTFT{\!}^{N,M}_{h,H}(\varphi;f)\Big|
\end{equation}
for different values of $N$ and equispaced shifts $x_l=hHl$ 
  on a grid in an interval $[-A,A)$.

Clearly this numerical error is dominated by the theoretical
\emph{uniform} error \linebreak $E^N_h(\mathcal{V}_\varphi;f)$ studied in Sections \ref{sec:main} and \ref{sec:weights window}.

As mentioned in \eqref{eq:nyq_preview}, the approximation error $E^N_h(\mathcal{V}_\varphi;f)$ can be estimated by Wiener amalgam tails,
\begin{equation} \label{eq:staper}
E^N_h(\mathcal{V}_\varphi;f) 
\leq \sup_{x\in\mathbb{R}}\big(\ch{h} \Tail(f_x\,\varphi,\tfrac{1}{\eta}) + \Tail(\widehat{f_x\,\varphi},\tfrac{1}{h})\big).
\end{equation}

When both $\varphi $ and $f$ are Gaussians, then $\mathcal{V}_\varphi f$ is a
some Gaussian of two variables. In this case, the exact, analytic expression
for $\mathcal{V}_\varphi f$ can be compared with the numerical output, and the
error \eqref{eq:STFT error for ex} can be computed exactly.
At the same time, accurate   tail estimates for Gaussians are
available, which we summarize in   Lemma \ref{lem:gaussian-tail-norm}.  
Thus we have expressions for both sides of \eqref{eq:staper}, and we
will find that they are very similar.  In other words, \emph{the theoretical
error estimates are in agreement with the experimental numerical
error. }

In addition we investigate the approximation of the STFT of a  Gaussian using a Hann window and compare it to the Gaussian window. 

The theoretical estimates are worst-case bounds, and often the observed errors 
rapidly approach machine precision. The experiments therefore focus on validating
several aspects predicted by the analysis: these are (i) error rates
in $h, \eta$ and $N$ that accurately match  the theoretical tail
estimates~\eqref{eq:staper},   
(ii)
the high accuracy of finite STFT computations with Gaussian windows, 
(iii)  situations in which Gaussian windows outperform the standard
windows with 
compact support, and (iv) the onset of aliasing near the Nyquist threshold.

\subsection{Gaussian signal, Gaussian tail}
\label{sec:gsgt}
We compute the discrete STFT and its error for the Gaussian function $f(t)=e^{-\pi t^2}$ with respect to the Gaussian window for the parameters
$$
 N=2^n,\quad n=2,\dots,6, \quad h=h_{\mathop{opt}}= 2^{-\frac{1}{4}} N^{-\frac{1}{2}}
$$  
(the term $h_{\mathop{opt}}$ is derived below).

The STFT and the spectrogram are, by straightforward computations,  
\begin{equation} \label{eq:stftgauss}
\mathcal{V}_\varphi f(x,\xi) = \tfrac{1}{\sqrt{2}} e^{-\frac{\pi}{2}(\xi^2+x^2)} e^{\pi \mathrm{i} x\xi},\qquad \qquad
\left|\mathcal{V}_\varphi f(x,\xi)\right|^2  = \tfrac{1}{2}e^{-\pi(\xi^2+x^2)}.
\end{equation}
They are concentrated near $(0,0)$. 

First we evaluate the discrete STFT and its error for the
(theoretically) optimal step size $h_{\mathop{opt}}$. 

\begin{figure}
\centering
\subfigure[$N=2^6$, STFT error $< 10^{-15}$.]{\includegraphics[width=.4\textwidth]{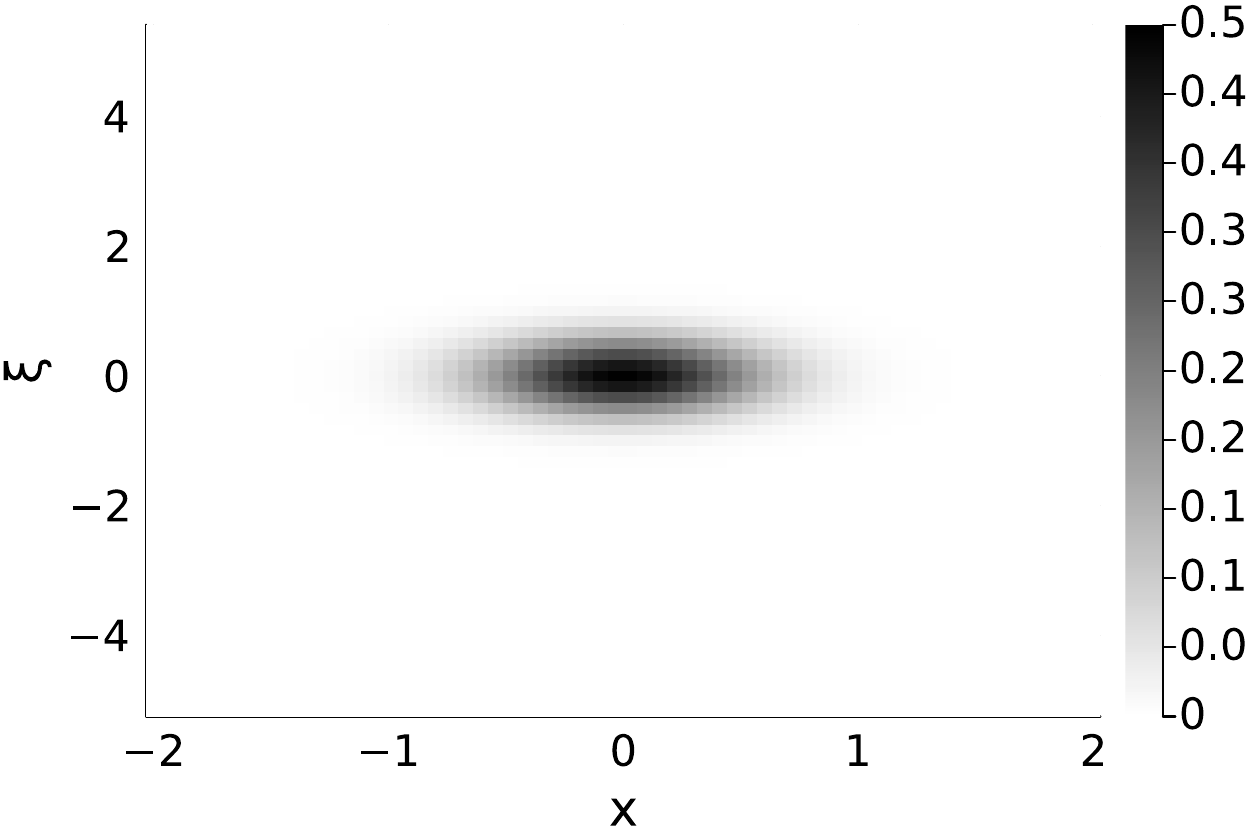}\label{sub:G000}}
\hspace{1cm}
\subfigure[$N=2^5$, STFT error $< 10^{-7}$]{\includegraphics[width=.4\textwidth]{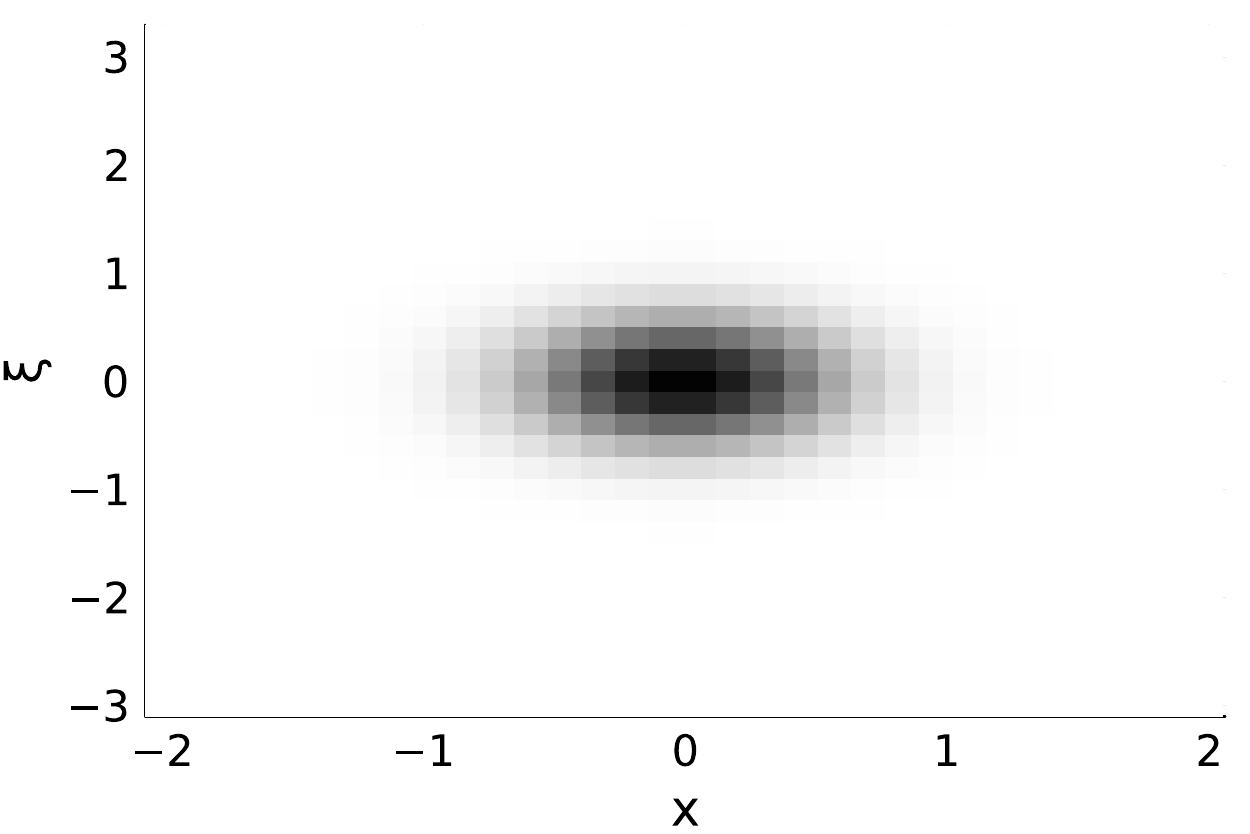}\label{sub:G001}}
\caption{Spectrogram approximation \eqref{eq:approx spec new new} for
  the Gaussian window and $f(t)=e^{-\pi t^2}$, with  $h=2^{-\frac{1}{4}} N^{-\frac{1}{2}}$ for $M=N$ equidistant shifts $x_l$ in $[-2,2]$. The STFT error refers to \eqref{eq:STFT error for ex}.}\label{fig:spec Gaussian}
\end{figure}

In Figures \ref{sub:G000} and \ref{sub:G001} we  approximate the
sampled  spectrogram $|\mathcal{V}_\varphi f(x_l,k\eta)|^2$ by the
discrete STFT algorithm and plot the expression 
\begin{equation}\label{eq:approx spec new new}
 \Big| h_{\mathop{opt}} \sum_{j\in[N]} f(jh_{\mathop{opt}}+x_l)\varphi(jh_{\mathop{opt}})\, e^{-2\pi\mathrm{i}\frac{kj}{N}} \Big|^2 \,.
\end{equation}

Figure \ref{sub:11} shows the STFT error \eqref{eq:STFT error for ex}. 
It is in accordance with the theoretical tail estimates established in \eqref{eq:theo tails}. The  STFT errors \eqref{eq:STFT error for ex} are smaller than $10^{-15}$ for \(N=2^6\) and below $10^{-7}$ for  $N=2^5$, respectively.
In view of the errors 
$10^{-15}$ in  Figure~\ref{sub:G000}   and $10^{-7}$ in
Figure~\ref{sub:G001}, the plot is an accurate representation of  
the correct spectrogram.  

To motivate the choice of $h_{\mathop{opt}}$, we use   Lemma \ref{lemma:11}
and   Lemma~\ref{lem:gaussian-tail-norm}. With these tail estimates the
theoretical error is   
\begin{equation}\label{eq:theo tails}
E^N_h(\mathcal{V}_\varphi;f) \leq \sup_{x\in\mathbb{R}} \big(\|f\|_\infty\Tail(\varphi,\tfrac{1}{\eta}) + \Tail(\widehat{f_x\,\varphi},\tfrac{1}{h})\big) 
\leq 3 \big(e^{-\pi (2\eta)^{-2}} \!\!+ e^{-\frac{\pi}{2} (2h)^{-2}}\big).
\end{equation}
  
Balancing the exponents $\pi (2\eta )^{-2} = \pi (2h )^{-2}/2$ and
$h\eta N=1$ yield
\begin{equation}
  \label{eq:gaussbal}
  h_{\mathop{opt}}= 2^{-\frac{1}{4}} N^{-\frac{1}{2}} \,.
\end{equation}

\subsection{Gaussian signal, Gaussian window versus Hann window}
\label{sec:gsgwhw}

Next we  compare the performance of the Gaussian window with the Hann
window.

(i) The choice of parameters is
$$
N= 2^6, \quad 1/\eta\in[1,10) \,.
$$

The Hann window $\varphi_{H,2}$ is supported on $[-1,1]$. By
Corollary~\ref{compwin}  the choice
of  $\eta = 1/2$ implies  that the truncation error vanishes. The  natural
choice for $h$  is therefore    
$h_{\mathop{opt}}=1/(\eta N) = 2/N$.

\begin{figure}
\centering
\subfigure[STFT error versus $\eta^{-1}\in [1,10)$ with $h=1/(\eta N)$ and $N=2^6$ is minimized for $\eta^{-1}=2$ for Hann and $\eta^{-1}\approx 6.6$ for the Gaussian window matching the balancing criteria marked in dashed black.]{\includegraphics[width=.4\textwidth]{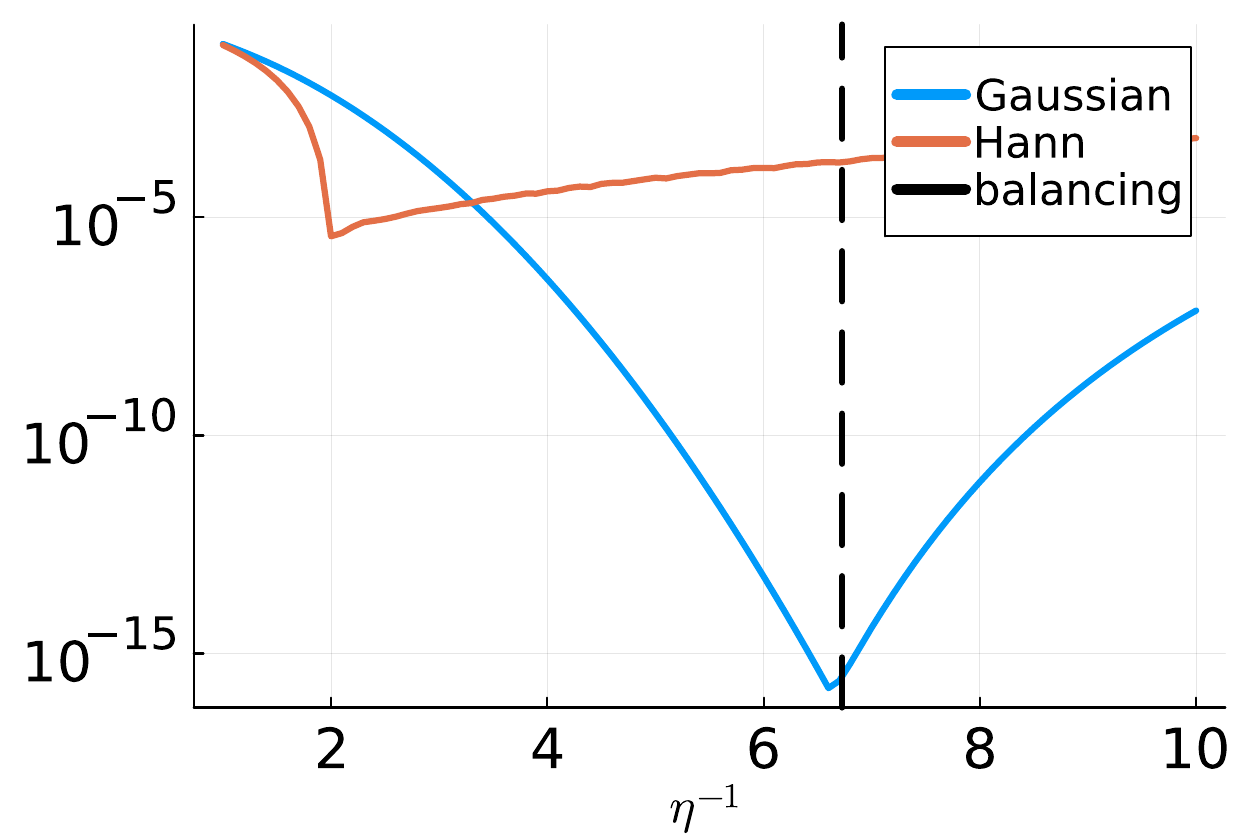}\label{sub:balancing}}
\hspace{1cm}
\subfigure[STFT error \eqref{eq:STFT error for ex} for the Hann window $\varphi_{H,2}$ with $h_{\mathop{opt}}=2/N$ and the Gaussian window $\varphi_G$ with $h_{\mathop{opt}}=2^{-1/4}N^{-1/2}$, where $N=2^n$. $\Tail(\widehat{f_x\,\varphi},h^{-1})$ is the reference bound.]{\includegraphics[width=.4\textwidth]{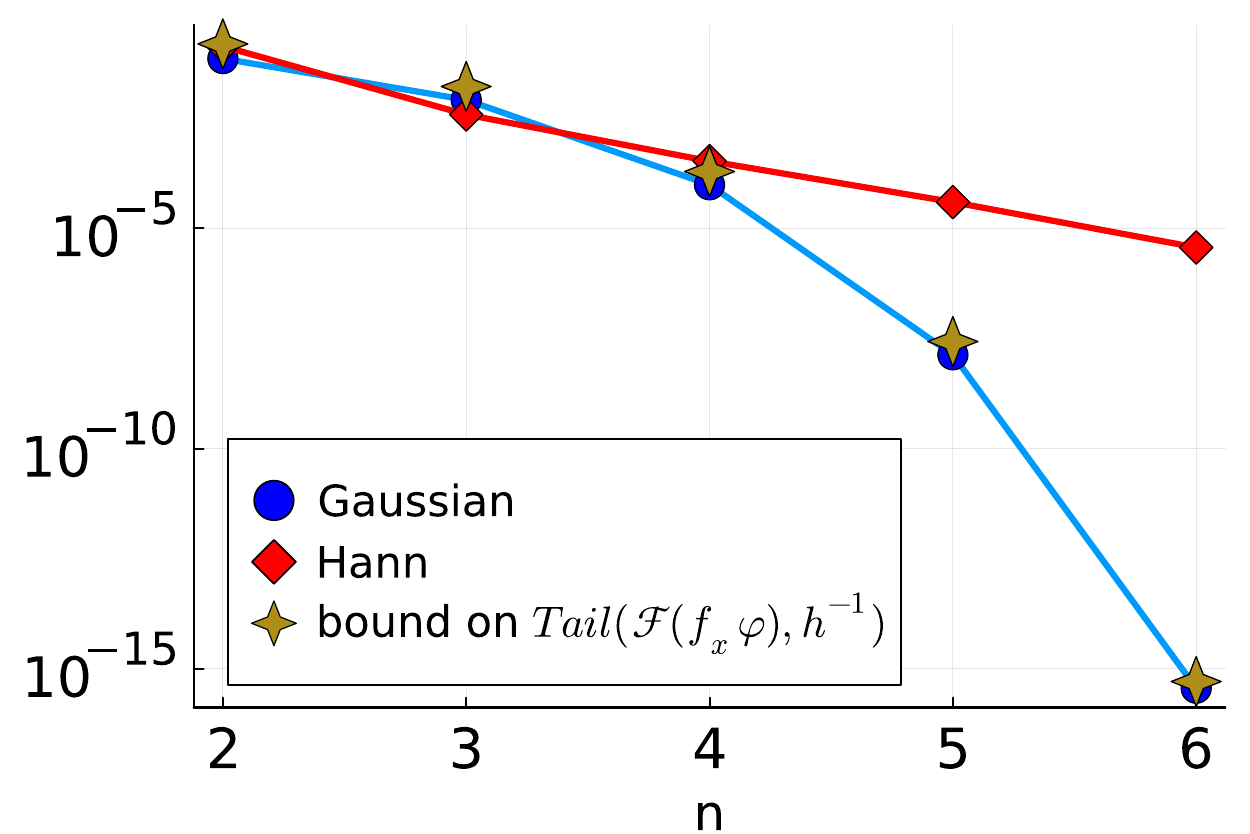}\label{sub:11}}
\caption{STFT error \eqref{eq:STFT error for ex} for $f(t)=e^{-\pi t^2}$ with respect to the Gaussian and the Hann window.}\label{fig:spec Gaussian2}
\end{figure}

To   verify this choice numerically for $N=2^6$, we vary $\eta $ in
the range  $1/\eta\in[1,10)$ and then 
compute  the STFT error~\eqref{eq:STFT error for ex}  for
$h=1/(N\eta)$. Figure~\ref{sub:balancing} shows  that
the error is minimized precisely at $1/\eta=2$, thus confirming the 
choice of $h_{\mathop{opt}}$.

For the Gaussian window, the minimum
occurs near $1/\eta=6.6$, see
Figure~\ref{sub:balancing}.  Again this result is in good agreement with
the value from the balancing rule  \eqref{eq:gaussbal},
$$
1/\eta_{\mathop{opt}} = N h_{\mathop{opt}}= 2^{-1/4} N^{1/2} \approx 6.7 \,.  
$$

(ii) We next study the STFT error as a function of the FFT length
$N=2^n$. 
The STFT error in Figure \ref{sub:11} shows that  windows with  finite support are not
necessarily optimal for finite STFT computations. 
The Hann window eliminates window truncation effects. However, it has
slower Fourier decay than  the Gaussian window  and the result is a
larger total  error, cf. Corollary \ref{compwin} and the discussion after it.

\subsection{Pure frequency, Gaussian window}
\label{sec:pfgw}

We compute the discrete STFT and its error for pure frequencies $f_r(t)  =e^{2\pi\mathrm{i} r t}$, $0 \leq r \leq 13$ for the parameters
$$
N= 2^8, \quad \eta = 2^{-3},\quad h= 2^{-5}.
$$
The  STFT
and the  spectrogram are computed as
\begin{equation}\label{eq:stftcexp}
\mathcal{V}_\varphi f_r(x,\xi)  = e^{-\pi(\xi-r)^2} e^{2\pi \mathrm{i} xr},\qquad\qquad \left|\mathcal{V}_\varphi f_r(x,\xi)\right|^2= e^{-2\pi(\xi-r)^2}.
\end{equation}
They are  concentrated around $\xi\approx r$ for all shifts $x$.

For this choice of parameters the tail estimate \eqref{eq:tail Fourier etc} yields  $\Tail(\varphi,\frac{1}{\eta}) \leq 10^{-21}$, which  is numerically negligible. Inequality (\ref{eq:pure freq}) implies  $\Tail(\widehat{f_x\,\varphi},\frac{1}{h})\leq e^{-\pi(\frac{ 1} {2h}-r)^2}$, so we obtain
\begin{equation}\label{eq:theo tails 2}
E^N_h(\mathcal{V}_\varphi;f) 
\leq 3 \big(10^{-21} \!\!+ e^{-\pi(\frac{1}{2 h}-r)^2}\big)  \qquad
\text{  for }  0\leq r\leq 1/(2h) \, . 
\end{equation}

\begin{figure}
\centering
\subfigure[$r=4$, STFT error~\eqref{eq:STFT error for ex} $<10^{-13}$]{\includegraphics[width=.4\textwidth]{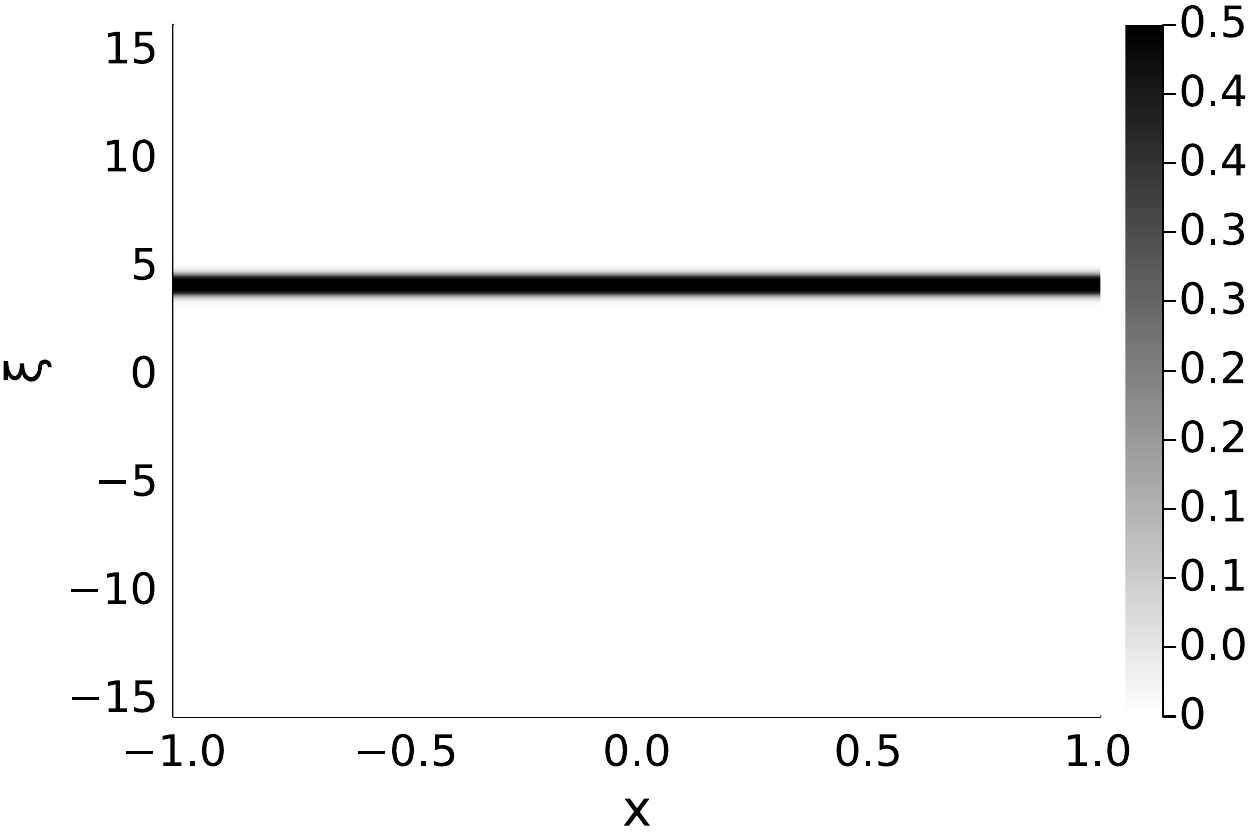}\label{subfig:pure 4}}
\hspace{1cm}
\subfigure[STFT error \eqref{eq:STFT error for ex} for $r\in [12,17)$ shows a sharp increase in $r\in[13,16)$.]{\includegraphics[width=.4\textwidth]{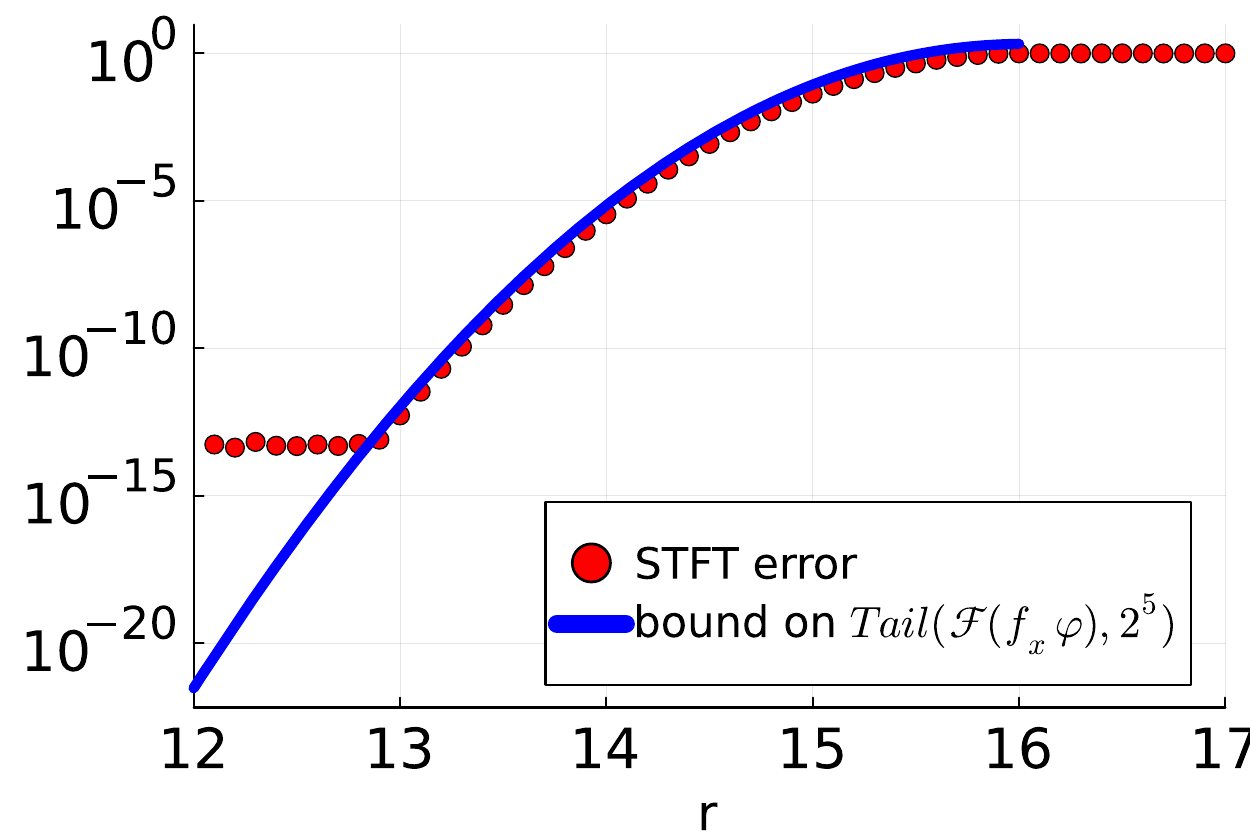}\label{subfigure:pure phase transition}}
\caption{Approximation of the STFT for $f(t)=e^{2\pi \mathrm{i}r t}$ with Gaussian window, $h=8/N$, $\eta=1/8$, and $N=2^8$. We use $M=N$ equidistant shifts $x_l$ in $[-1,1]$.}\label{fig:spec Gaussian 2}
\end{figure}

Figure \ref{subfig:pure 4} therefore shows an accurate representation of the spectrogram
for
\(r = 4\).

Next  we  study how the error depends on the frequency $r$.  
Figure \ref{subfigure:pure phase transition} indicates that the error
undergoes a sharp transition near  \(r = 13\).
As \(r\) approaches the Nyquist frequency \(1/(2h)=16\), the STFT error becomes significant. This error
is in agreement  with the tail bound
$\Tail(\widehat{f_x\,\varphi},\frac{1}{h})\leq
e^{-\pi(\frac{1}{2h}-r)^2}$ for the range $13\leq r\leq 16$, shown in
blue. For the range $0\leq r<13$ the error floors around $10^{-14}$,
which is explained by limited machine precision in $64$-bit floating
point arithmetic. Thus, the numerical observations align perfectly
with the  theoretical estimates derived from the Nyquist principle for the DFT.   

\subsection{Chirp, Gaussian window}
We compute  the discrete STFT and its error for the chirp $f(t)=e^{2\pi \mathrm{i} rt^2}$,  $r>0$ for the set of parameters
\begin{equation*}
  N=2^8,\quad  \eta = 2^{-3},\quad h= 2^{-5}, \quad A \in [3,9],\quad\text{ and }\quad r=1 \,.
\end{equation*}
Here $[-A,A)$ is the interval that contains the equispaced shifts $x_l $, see Section \ref{sec:stftalg} .

The STFT and spectrogram are 
\begin{equation}\label{eq:stftchirp}
\begin{split}
\mathcal{V}_\varphi f(x,\xi)  &=   \frac{e^{2\pi\mathrm{i}rx^2} e^{-\frac{2\pi\mathrm{i} r}{1+4r^2}(\xi-2rx)^2} }{\sqrt{1-2\mathrm{i}r}} e^{-\frac{\pi}{1+4r^2}(\xi-2rx)^2},\\
\left|\mathcal{V}_\varphi f(x,\xi)\right|^2 &=\frac{e^{-\frac{2\pi }{1+4r^2}(\xi-2rx)^2}}{\sqrt{1+4r^2}}. 
\end{split}
\end{equation}
These identities result from straightforward computations; for a
verification one uses  the Fourier transform of a complex valued Gaussian, see, e.g.,~\cite[Lemma 1.5.1]{GroechenigBook}.
The STFT and the spectrogram are concentrated around the line $\xi\approx 2rx$.

\begin{figure}
\centering
\subfigure[$A=4$, STFT error $< 10^{-13}$]{\includegraphics[width=.4\textwidth]{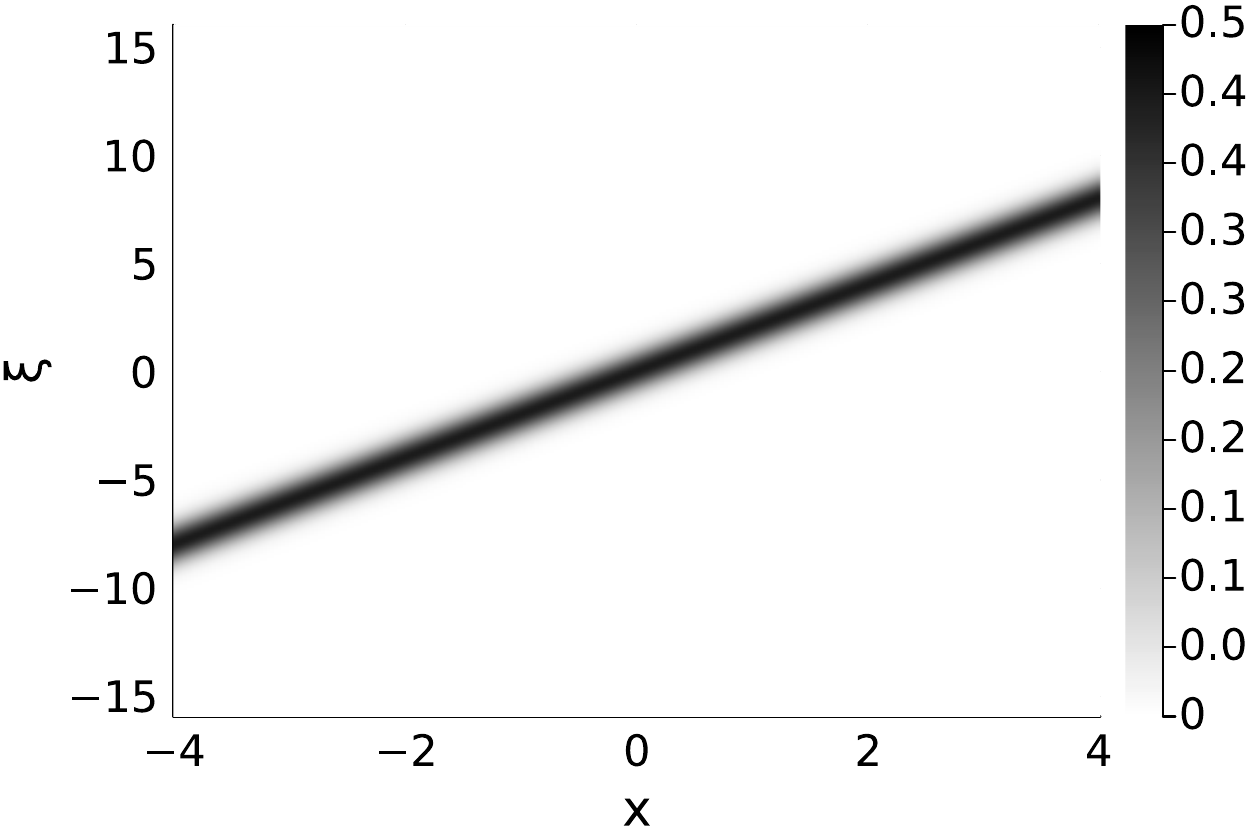}\label{subfig:chirp}}
\hspace{1cm}
\subfigure[Error \eqref{eq:STFT error for ex} for $A\in[3,9)$ when $x_l\in[-A,A)$ and bound on $\Tail(\widehat{f_x\,\varphi},2^{5})$ for $|x|\leq A$. ]{\includegraphics[width=.4\textwidth]{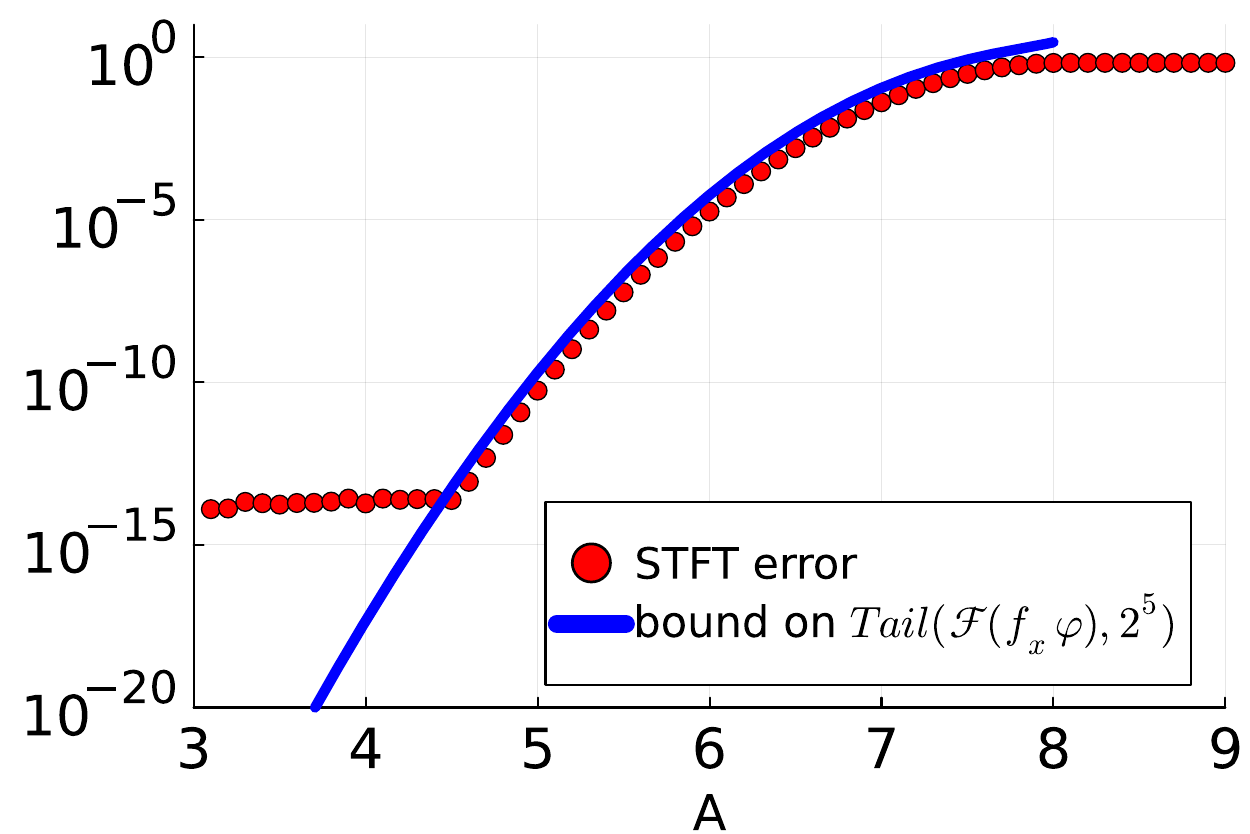}\label{subfig:phaser}}
\caption{Approximation of the STFT for $f(t)=e^{2\pi \mathrm{i}t^2}$ with Gaussian window, $h=8/N$, $\eta=1/8$, and $N=2^8$. We use $N$ equidistant shifts $x_l$ in $[-A,A]$. For $A\leq 4.5$, the STFT error reaches a floating-point floor of approximately $10^{-14}$}\label{fig:spec Gaussian 3}
\end{figure}

In this experiment we compute the error of the discrete STFT for
$N$ equidistant shifts $x \in [-A,A]$, and we vary the length of the
sampling interval with  parameters $A\in[3,9]$. In Figure
\ref{subfig:chirp}  the discrete STFT is plotted  for $A=4$. Figure
\ref{subfig:phaser} depicts the STFT approximation error
\eqref{eq:STFT error for ex} as a funtion of $A$. It  undergoes a sharp transition
starting at $A=4.5$ and quickly overshoots $0.66$ when $A=8$ is
approached.  

To account for this behavior,
observe that the (distributional)  Fourier transform of $f(t)=e^{2\pi
  \mathrm{i}rt^2}$ is
$\widehat{f}(\xi)=\frac{1}{\sqrt{2r}}e^{\mathrm{i}\frac{\pi}{4}}
e^{-\mathrm{i}\frac{\pi}{2r}\xi^2}$, which has constant
modulus. Consequently, $\widehat{f}$ has no decay and thus  does not
belong to the amalgam space $W(\cC , \ell ^1)$. It therefore does not
have  a convergent tail required for Theorem \ref{tm:tails only000}. \\
This reflects the impossibility of obtaining a small bound that is uniform over all shifts $x \in \mathbb{R}$. 
To explain the numerical behavior, a finer analysis is needed. 

\paragraph*{Nyquist tail estimates explain the numerical STFT error}
The tail bounds for the Fourier transform (Theorem \ref{tm:Nyquist}) in combination with Lemma \ref{lemma:11} and Lemma \ref{lem:gaussian-tail-norm}
lead to an $x$-dependent error bounded by 
\begin{align}\label{eq:super ester}
  E^N_h(\mathcal{V}_\varphi;f)(x) 
& \leq   \Tail (f_x \varphi , \frac{1}{\eta}) + \Tail (\widehat{f_x \varphi },
  \frac{1}{h}) \notag \\
& \leq \frac{2e^{-\frac{\pi} {4 \eta^2}}}{1-e^{-\pi (\eta^{-1}+1)}} +\frac{2(1+4r^2)^{-1/4}}{1-e^{-\frac{\pi}{1+4r^2}(h^{-1}-4r|x| +1)}}
 e^{-\frac{\pi}{1+4r^2} (\frac{{1}}{2 h}-2r|x|)^2},
\end{align}
provided that $|x|\leq \frac{1}{4rh}$.

For the set of parameters described above
 we obtain $\Tail(f_x\,\varphi,\frac{1}{\eta})\leq 10^{-21}$, while $\Tail(\widehat{f_x\,\varphi},\frac{1}{h})$ depends on $x$ and the bound is shown in Figure \ref{subfig:phaser} (blue line).  The STFT error shown in Figure \ref{subfig:phaser}  is driven by $\Tail(\widehat{f_x\,\varphi},\frac{1}{h})$ with $|x|=A$ for $A\geq 4.5$, while $\Tail(f_x\,\varphi,\frac{1}{\eta})$ is negligible. Thus, the theoretical bound in \eqref{eq:super ester} derived from the Nyquist principle for the DFT explains the observed numerical behavior.

\section{Noisy  sample values}\label{sec:noise 00}

Since practical measurements rarely provide exact samples $f(jh+x)$,
we
need to understand the effect of noise in the computation of the STFT.
We assume that instead of precise values $f(jh+x)$ we are given the
corrupted samples $f(jh+x)+\varepsilon_j(x)$. The noise term
$\varepsilon_j(x)$ models measurement errors  and discretization errors. Thus the noisy samples 
\begin{equation*}
f^\varepsilon(jh+x)= f(jh+x)+\varepsilon_j(x),
\end{equation*}
 are given as the input for the computation of the STFT. The noise
 contribution to the  STFT error is of the order
 $\|f-f^\varepsilon\|_\infty$, as stated in the following proposition. 
\begin{prop}\label{prop:noise}
If $\varphi\in W(\mathcal{C},\ell^1)$ and $f$ is continuous and bounded, then the STFT error using perturbed samples obeys
\begin{align*}
\Big| \mathcal{V}_\varphi f (x,\xi) - h \sum_{j\in[N]} f^\varepsilon(jh+x)\varphi(jh) e^{-2\pi\mathrm{i}jh\xi}  \Big| \leq 
E^N_h(\mathcal{V}_\varphi;f)  +   \|f-f^\varepsilon \|_\infty\,\|\varphi\|_{W(\mathcal{C},\ell^1)}.
\end{align*}
\end{prop}
Thus the noise level $\|f-f^\varepsilon\|_\infty\leq\epsilon$ contributes linearly by adding $\epsilon\,\|\varphi\|_{W(\mathcal{C},\ell^1)}$ to the error bound for $E^N_h(\mathcal{V}_\varphi;f)$.
\begin{proof}[Proof of Proposition \ref{prop:noise}]
The STFT error satisfies 
\begin{align*}
\lefteqn{\Big| \mathcal{V}_\varphi f (x,\xi) - h \sum_{j\in[N]}
  f^\varepsilon(jh+x)\varphi(jh) e^{-2\pi\mathrm{i}jh\xi}  \Big|} \hspace{4cm}\\
&\leq \Big| \mathcal{V}_\varphi f (x,\xi) - h \sum_{j\in[N]}
                                                   f(jh+x)\varphi(jh) e^{-2\pi\mathrm{i}jh\xi}  \Big| \\
  &\qquad \qquad + \Big| h \sum_{j\in[N]}
      \left(f(jh+x)- f^\varepsilon(jh+x) \right) \varphi(jh)\Big| \\
  &  \leq E^N_h(\mathcal{V}_\varphi;f) +   h \sum_{j\in[N]}  |\varphi(jh)|\, \|f-f^\varepsilon \|_\infty   \,.
\end{align*}
It remains to verify
that $h \sum_{j\in[N]}  |\varphi(jh)|\leq \|\varphi\|_{W(\mathcal{C},\ell^1)}$.
This is standard, see also  Lemma \ref{lemma:discrete to WA} (i) for $N=0$. 
\end{proof}

To address random noise, consider perturbations by a stochastic process $Z$, 
\begin{equation}\label{eq:f noisy random}
f^\varepsilon(t)=f(t)+\epsilon Z(t),\qquad \epsilon>0.
\end{equation}
For simplicity, let $Z$ be a real-valued, stationary centered Gaussian process with covariance kernel $\mathbb{E}\bigl[ Z(s) Z(t) \bigr]
=
\kappa(s-t)$. 
The noise level $\epsilon$ enters linearly into the error bound. 
\begin{prop}\label{prop:random ester}
If $\varphi\in W(\mathcal{C},\ell^1)$ and $f$ is continuous and bounded, then, for every $0<\delta<1$, with probability at least $1-\delta$,
\begin{equation}\label{eq:random left h side}
  \begin{aligned}
    \max_{l=1,\dots,M}\max_{k\in[N]}\,\, &\Big| \mathcal{V}_\varphi f (x_l,k\eta) \!-\! h \!\!\sum_{j\in[N]} \!\!f^\varepsilon(jh+x_l)\varphi(jh) e^{-2\pi\mathrm{i}\frac{kj}{N}}  \!\Big|\! \\\leq& 
    E^N_h(\mathcal{V}_\varphi;\!f)  +   \epsilon   \|\varphi\|_{W(\mathcal{C},\ell^1)} \sqrt{2\kappa(0)\log\tfrac{2NM}{\delta}} \,.
  \end{aligned}
\end{equation}
\end{prop}
The proof is  in Section \ref{sec:prand}.  Refined models are  beyond the present scope.

\section{Uniform tail estimates for the DFT -- the Nyquist principle}\label{sec:Fourier}
We now move to the proofs of the error estimates. Recall that 
the STFT of $f$ is the Fourier transform of the localized signal $f_x\, \varphi$, where $f_x(t)=f(t+x)$,
\begin{equation*}
\mathcal{V}_{\varphi}f(x,\xi) = \widehat{f_x\,\varphi} \,(\xi).
\end{equation*}
By \eqref{eq:DSTFT} this Fourier transform is approximated by a DFT.
To estimate the approximation error of the STFT, we therefore begin
with estimates for the classical Fourier transform $\mathcal{F}$ of an
arbitrary function $g$ in place of  $f_x\,\varphi$. As in
\cite{EhlerGrochenigKlotz} and analogous to Section \ref{sec:num
  precise} for $x=0$ and $\varphi\equiv1$, discretization of the
integral and truncation   yield 
\begin{align*}
\widehat{g}(\xi)=(\mathcal{F}g)(\xi) = \int_{-\infty}^\infty g(t)e^{-2\pi \mathrm{i} \xi t}\,dt & \approx 
h\sum_{j\in\Z} g(hj)e^{-2\pi \mathrm{i} \xi hj}\approx h\sum_{j\in[N]} g(hj)e^{-2\pi \mathrm{i} \xi hj}.
\end{align*}
The latter  term can be efficiently evaluated for general $\xi$ by the nonequispaced FFT \cite{Potts 0,Keiner 2}.
We define the corresponding error for $\xi$ below the Nyquist frequency $1/(2h)$ by
\begin{equation}\label{eq:E after}
E^N_h(\mathcal{F};g):=\sup_{\xi\in [-\frac{1}{2h},\frac{1}{2h})} \Big| \widehat{g}(\xi) - h \sum_{j\in[N]} g(jh) e^{-2\pi\mathrm{i}jh\xi}\Big|. 
\end{equation}
For $\xi=k \eta $, the identity $h\eta N =1$ implies $\xi hj = \frac{k
  j}{N}$, so that the values $\widehat{g}(k\eta)$ are approximated by
the discrete Fourier transform and 
\begin{equation*}
\left(\widehat{g}(k\eta)\right)_{k\in[N]} \approx h \,\mathcal{F}_N
\left(g(jh)_{j\in[N]}\right) \, .
\end{equation*}
While the main estimates
for approximation of the \ft\ by the DFT
in \cite{EhlerGrochenigKlotz} are formulated in averaged
$\ell^2$-norms, here we are interested in  uniform tail estimates derived in the proof of \cite[Proposition 6.1]{EhlerGrochenigKlotz}. 
First though we need some preparatory inequalities.  
\begin{lem}\label{lemma:discrete to WA}
  If $g\in W(\mathcal{C},\ell^1)$ and
  $N,1/h, hN,L \in2\N$, then
\begin{align*}
h \sum_{j\in\Z\setminus[N]} |g(jh)| & \leq \ch h \Tail(g,Nh),\\
\sup_{\xi \in [-\frac{L}{2},\frac{L}{2})} \sum_{l\in \mathbb{Z}\setminus\{0\}}
\left|g\!\left(\xi + l L\right)\right|  
& \le \Tail(g,L).
\end{align*}
\end{lem}
These estimates are {inherited} from \cite[Proofs of
Lemma 4.3 and Prop.~6.1]{EhlerGrochenigKlotz}. For completeness we provide a streamlined proof.
\begin{proof}
  (i) The requirement $j\in\Z\setminus[N]$ leads to $jh\not\in \big[-\tfrac{N}{2}h,\tfrac{N}{2}h\big)$.
Thus for every $j$ there is $l_j\in \Z\setminus[Nh]$ such that $jh\in[l_j,l_j+1)$. 
Since there are exactly  $ h^{-1 } \in 2\N$ sampling points $jh$ in every interval $[l,l+1)$, we obtain
\begin{equation*}
h \sum_{j\in\Z\setminus[N]} |g(jh)|
\leq   \sum_{l\in\Z\setminus[Nh]} \sup_{t\in[l,l+1)}|g(t)| = \Tail(g,Nh)
\, .
\end{equation*}

(ii) The second inequality is verified analogously. Fix $\xi\in [-\frac{L}{2},\frac{L}{2})$. Then  $\xi + l L \not\in \big[-\tfrac{L}{2},\tfrac{L}{2} \big)$, for all $l\in \mathbb{Z}\setminus\{0\}$. 
Thus, for every  $l\in \mathbb{Z}\setminus\{0\}$, there is $m_{l}\in\Z \setminus [L]$ such that 
$\xi + l L \in [m_l,m_l+1)$. 
This leads to the inequality 
\begin{equation*}
\left| g\!\left(\xi + l L\right)\right|
\le
\sup_{t\in[0,1)} |g(t+ m_{l})|.
\end{equation*} 
The map $l\mapsto m_{l}$ is injective because the points $\xi + lL$ are spaced by $L\geq 2$, hence cannot lie in the same unit interval. This yields
$$
\sum_{l\in \mathbb{Z}\setminus\{0\}}
\left|g\!\left(\xi + l L\right)\right|  
\le
\sum_{m\in\Z\setminus[L]}
\sup_{t\in[m,m+1)} |g(t)| = \Tail(g, L)\, ,
$$
which concludes the proof of Lemma \ref{lemma:discrete to WA}.
\end{proof}
The above proof is one of the places, where it is most convenient to
use the assumption $1/h \in 2\N$. Then $1/(2h)\in \N$, which is compatible with
the definition of Tail, and, moreover, an interval of length $1$ contains
$\lceil 1/h \rceil $ points of the form $jh$, so that $h\lceil 1/h
\rceil =1 $ rather that representing a number close to $1$.

Under the standing assumptions in \eqref{eq:2half cond}, 
we now establish the
main technical 
estimate of the paper: a Wiener amalgam tail estimate for
\(E^N_h(\mathcal{F};g)\) in \eqref{eq:E after}.

\begin{tm}[Nyquist principle for the DFT]\label{tm:Nyquist}
  Let $1/h,1/\eta\in 2\N$.
  If $g,\widehat{g}\in W(\mathcal{C},\ell^1)$, then 
\begin{equation*}
E^N_h(\mathcal{F};g)
\leq \ch h \Tail(g,\tfrac{1}{\eta}) + \Tail(\widehat{g},\tfrac{1}{h}). 
\end{equation*}
\end{tm}
This  estimate 
is 
implicit  in the proof of Proposition 6.1 of
\cite{EhlerGrochenigKlotz} and is also derived in \cite{Potts 1}.  We make  it explicit  because its interpretation in terms of tails separate time and frequency. It  provides the key ingredient for the uniform STFT analysis.

\begin{proof}[Proof of Theorem \ref{tm:Nyquist}]
Following the proof of  \cite[Proposition 6.1]{EhlerGrochenigKlotz},
we decompose the error into a discretization term  and a  truncation
term as follows: 
\begin{align*}
\Big| \widehat{g}(\xi) - h \sum_{j\in[N]} g(jh) e^{-2\pi\mathrm{i}jh\xi}\Big|  &\leq 
\big| \widehat{g}(\xi) - h \sum_{j\in\Z} g(jh) e^{-2\pi\mathrm{i}jh\xi}\big| \\ 
& \qquad  + 
\Big|h \sum_{j\in\Z} g(jh) e^{-2\pi\mathrm{i} jh\xi}- h \sum_{j\in[N]} g(jh) e^{-2\pi\mathrm{i}jh\xi}\Big|.
\end{align*}

(i) We deal with the second term first. Lemma \ref{lemma:discrete to WA} leads to
\begin{align*}
\Big| h\sum_{j\in\Z} g(jh) e^{-2\pi\mathrm{i}jh\xi} - h\!\! \sum_{j\in[N]} g(jh) e^{-2\pi\mathrm{i}jh\xi}\Big|
 &\leq  h\!\!\! \sum_{j\in\Z\setminus[N]}\!\! |g(jh)|\\
 & \leq  \ch h \Tail(g,Nh) = \ch h \Tail(g,\tfrac{1}{\eta}) \, ,
\end{align*}
because $h\eta N=1$ and $1/\eta \in 2 \N$.

(ii) To bound the first term, we use the Poisson summation formula,
which asserts that 
\begin{equation*}
h\sum_{j\in\Z} g(jh) e^{-2\pi\mathrm{i}jh \xi} = \sum_{l\in\Z}
\widehat{g}(\xi+l/h) \, .
\end{equation*}
Since $ g, \hat g \in W(\cC , \ell ^1)$, the  series converge pointwise \cite[Lemma 4]{gro99}, see also \cite[Lemma 4.2]{EhlerGrochenigKlotz}. 
  Lemma \ref{lemma:discrete to WA} for $\widehat{g}$ and the choice $L=h^{-1}$  lead to 
\begin{align*}
\big| \widehat{g}(\xi) - h \sum_{j\in\Z} g(jh)
  e^{-2\pi\mathrm{i}jh\xi}\big| & =\Big|\sum_{l\in\Z\setminus\{0\}}
        \widehat{g}(\xi+l/h)\Big| \\ 
&\leq \sup _{\xi \in [-L/2,L/2]} \sum_{l\in\Z\setminus\{0\}} \left|\widehat{g}(\xi+l/h) \right|
  = \Tail(\widehat g,\tfrac{1}{h}).
\end{align*}
\end{proof}

\begin{rem}\label{rem:Nyquist tailer}
The two tails are associated to two causes. 
$\Tail(g,\frac{1}{\eta})$ is the truncation error  and  results from  replacing the
infinite integral by an observation interval of length $hN=1/\eta$.  Whereas
$\Tail(\widehat g,\frac{1}{h})$ is the aliasing error and is  caused by frequency
content beyond the Nyquist threshold $\frac{1}{2h}$.

These derivations are not new. We note that the analysis is closely related to the error
  analysis of the cardinal series~\cite{Higgins96,BuHiSte05}; it is therefore
  justified to speak of Theorem~\ref{tm:Nyquist} as a Nyquist
  principle for the DFT by Wiener amalgam tails. 

In the special case where $g$ is bandlimited with bandwidth $1/h$, then $\mathrm{supp}\,
\widehat{g} \subseteq [-\frac{1}{2h},\frac{1}{2h}]$ and thus
$\Tail(\widehat g,\frac{1}{h}) = 0$. In this case, 
$h \sum_{j\in\Z} g(jh)  e^{-2\pi\mathrm{i}jh\xi}$ is just the Fourier series of
  $\hat{g}$, and $g$ can be reconstructed from its samples by the
  classical Whittaker-Kotelnikov-Shannon  sampling formula. If
  $|\hat{g}(\xi)|$ has some  decay,  then the error analysis of the cardinal series is related to our approach. 
\end{rem}

As a consequence of Theorem~\ref{tm:Nyquist} and the elementary tail
estimate  (\ref{eq:tail by WA}), the error $E^N_h(\mathcal{F};g)$ is majorized by the following Wiener amalgam norms.
 \begin{cor}\label{tm:Nyquist2}
 Assume that the weights $v$ and $w$ are monotone. If $g\in W(\mathcal{C},\ell^1_v)$ and $\widehat{g}\in W(\mathcal{C},\ell^1_w)$, then
\begin{align*}
E^N_h(\mathcal{F};g)
& \leq  
\frac{\|g\|_{W(\mathcal{C},\ell^1_v)}}{v(\frac{1}{2\eta})}+\frac{\|\widehat{g}\|_{W(\mathcal{C},\ell^1_w)}}{w(\frac{1}{2h})}.
\end{align*}
\end{cor}
 Estimates similar to Corollary~\ref{tm:Nyquist2} have
been obtained in~\cite{Potts 1}.
\section{Proofs}\label{sec:WA}
In this section we prove the abstract error estimate of Theorem
\ref{tm:tails only000} and the elementary, but technical tails
estimates for the Gaussian window that were used in Section~\ref{sec:numerics}.

\subsection{Tails -- Proof of Theorem \ref{tm:tails only000}}\label{sec:tailsproof}

To prove Theorem \ref{tm:tails only000}, we recall  that the
$x$-dependent STFT error $E^N_h(\mathcal{V}_\varphi;f)(x) $ in
\eqref{eq:error def-xx} is just the Fourier transform  error $E_h^N (\mathcal{F},
f_x \varphi )$ in \eqref{eq:E after}.  After taking the supremum over $x$, we obtain 

\begin{equation}\label{eq:errstbyft}
E^N_h(\mathcal{V}_\varphi;f) = \sup_{x\in\mathbb{R}} \,E^N_h(\mathcal{F};f_x\varphi).
\end{equation}
We apply Theorem \ref{tm:Nyquist} to $g=f_x\, \varphi$ and then estimate the tails $\Tail(f_x\varphi,\frac{1}{\eta})$ and $\Tail(\widehat{f_x\varphi},\frac{1}{h})$. 
As mentioned in Section \ref{sec:main}, our goal is to make as few
assumptions as possible on  the signal $f$,  but to impose stronger
assumptions on the window $\varphi$.

The decay of $\Tail(f_x\varphi,\frac{1}{\eta})$ is 
controlled by the  tail of $\varphi$ measured in a Wiener amalgam norm. 
\begin{lem}\label{lemma:11}
If $\varphi\in W(\mathcal{C},\ell^1)$ and $f:\mathbb{R}\to\C$ is bounded, then 
\begin{equation*}
\Tail(f_x\,\varphi,\tfrac{1}{\eta}) \leq \|f\|_\infty\,\Tail(\varphi,\tfrac{1}{\eta}).
\end{equation*}
\end{lem}
\begin{proof}
This follows from  the elementary estimate
\begin{align*}
  \Tail(f_x\,\varphi,\tfrac{1}{\eta}) & = \!\!\!\!\!\sum_{l\in\Z\setminus[\frac{1}{\eta}]} \sup_{t\in[l,l+1)}|f(t+x)|\, |\varphi(t)|\\
                      &   \leq \|f\|_\infty  \,\,\, \sum_{l\in\Z\setminus[\frac{1}{\eta}]} \sup_{t\in[l,l+1)}|\varphi(t)|=\|f\|_\infty\,\Tail(\varphi,\tfrac{1}{\eta}).
\end{align*}
\end{proof}

The bound on $\Tail(\widehat{f_x\varphi},\frac{1}{h})$ is more involved and
needs some preparation. While Lemma \ref{lemma:11} requires $f$ to be
bounded, this fact does not even imply that its Fourier transform is a function. We therefore extend the notion of Wiener amalgam tails to Borel measures $\mu$ such that 
\begin{equation*}
\Tail_\cM (\mu,L):=\sum_{l\in\mathbb{Z}\setminus [L]} |\mu|([l,l+1)),
\end{equation*}
where $|\mu|([l,l+1))$ denotes the total variation of  $\mu$ on
$[l,l+1)$. Accordingly, the Wiener amalgam space  $W(\mathcal{M}, \ell^1_w)$ consists of all
Borel measures $\mu$ on $\mathbb{R}$ satisfying
$$
\|\mu\|_{W(\mathcal{M}, \ell^1_w)} := \sum_{l\in\mathbb{Z}} |\mu|([l,l+1))\, w(l) < \infty,
$$
cf.~\cite{Feichtinger00,GroechenigBook,Heil}. By  identifying a
function $f$ with the absolutely continuous measure $f(x)dx$,  the
space $W(\mathcal{C}, \ell^1_w)$ is contained in  $W(\mathcal{M}, \ell^1_w)$
and satisfies  the embeddings 
\begin{align}
\|f\|_{W(\mathcal{M}, \ell^1_w)} &\leq \|f\|_{W(\mathcal{C},
  \ell^1_w)} \, ,  \notag \\  
\Tail_\cM (f,L) &\leq\Tail  (f,L) \, . \label{eq:emb1}
\end{align}
The amalgam space  $W(\mathcal{M}, \ell^1_w)$ is not  just a technical
device, it is useful because $W(\mathcal{M}, \ell^1_w)$  contains many function
classes that are relevant in signal processing.  
For instance, the   Fourier trans\-form of the constant function $1$
is the point measure $\delta $ 
supported at $\{0\}$, and this is a Borel measure with finite Wiener
amalgam norm $\|\delta\|_{W(\mathcal{M}, \ell^1_w)} = w(0)=1$. Almost
periodic functions of the form $f(x) = \sum _{k\in \Z } a_k e^{2\pi i
  \lambda _k x}$ with a uniformly separated sequence of frequencies
$\lambda _k$ and summable coefficients $\sum _{k\in \Z } |a_k| w_k  <\infty
$ have the Fourier transform $\sum _{k\in \Z } a_k \delta _{
  \lambda _k}$ and are in $W(\mathcal{M}, \ell^1_w)$.

We estimate the tail of $\widehat{f_x\,\varphi}$ by slightly longer tails of $\widehat{\varphi}$ and $\widehat{f}$. 
\begin{prop}\label{lemma:22}
Let $1/h\in 4\N$.  If  $\widehat{\varphi}\in W(\mathcal{C},\ell^1)$ and $\widehat{f}\in W(\mathcal{M},\ell^1)$, then 
\begin{equation*}
\Tail(\widehat{f_x\,\varphi},\tfrac{1}{h})\leq 
2 \Tail(\widehat{\varphi},\tfrac{1}{2h}-2)
\|\widehat{f}\|_{W(\mathcal{M},\ell^1)}  + 2\Tail _\cM (\widehat{f},\tfrac{1}{2h}) \|\widehat{\varphi}\|_{W(\mathcal{C},\ell^1)} .
\end{equation*}
\end{prop}
\begin{proof}[Proof of Proposition \ref{lemma:22}]
The assumption $\widehat{f}\in W(\mathcal{M}, \ell^1)$ implies that
$\widehat f$ is a bounded Borel measure, and, by standard results of
Fourier analysis, e.g., \cite{Grafakos},
$f$ is a bounded continuous function.  
 We write $\mu:=\widehat f$ and observe $\widehat{f_x\,\varphi}=
(e^{2\pi i x (\cdot)}
 \, \mu )* \widehat\varphi$, which implies  
$$
|\widehat{f_x\,\varphi}\,(\xi)|
\le
(|\mu| * |\widehat\varphi|)(\xi)
=
\int_{\bR} |\widehat\varphi(\xi-t)|\, \mathrm{d}|\mu|(t).
$$
We decompose the real line into a union of intervals
$\bR=\bigcup_{m\in\Z}[m,m+1)$. For $t\in[m,m+1)$ and $\xi\in[l,l+1)$,
we have 
$ 
\xi-t\in 
[l-m-1,l-m+1)$,  
and thus we obtain
\begin{align}
\sup_{\xi\in[l,l+1)} \!\!|\widehat{f_x\,\varphi}\,(\xi)| 
& \leq \sum_{m\in\Z}
|\mu|([m,m+1)) \sup_{u\in[l-m-1,l-m+1)} \!\!|\widehat\varphi(u)| 
.\label{eq:splitter}
\end{align}
Note that $\sup_{\xi\in[l,l+1)} \!\!|\widehat{f_x\,\varphi}\,(\xi)|$
is well-defined as a function,  because   $\hat \phi \in W(\cC ,L^1 )$ and $\mu $ is a
Borel measure.  We now introduce the local quantities 
\begin{align*}
a_l=\sup_{\xi\in[l,l+1)} |\widehat{f_x\,\varphi}(\xi)|,\quad
b_m = |\mu|([m,m+1)),\quad
c_k = \sup_{u\in[k,k+1)}|\widehat\varphi(u)|, 
\end{align*}
which are the summands of the respective tails. In this notation,
\eqref{eq:splitter} reads as
\begin{equation}
  \label{eq:spl2}
a_l \leq  \sum_{m\in\Z} b_m (c_{l-m} + c_{l-1-m}) = (b\ast c)(l) +
(b\ast c)(l-1) \, .  
\end{equation}
From this point onward, the estimates therefore rely on the
convolution properties of sequences. 
Summing over the inequality \eqref{eq:splitter} yields 
$$
\sum_{l\notin[\frac{1}{h}]}a_l
\le 
\sum_{l\notin[\frac{1}{h}]} 
\sum_{m\in\mathbb Z} b_m(c_{l-m}+c_{l-m-1}).
$$
We split the sum over $m$ into two parts  according to
$m\in[\frac{1}{2h}]= \{ -\frac{1}{4h}, \dots , \frac{1}{4h} - 1 \}$ and
$m\notin[\frac{1}{2h}]$. If $l\notin[\frac{1}{h}]$ and  
$m\in[\frac{1}{2h}]$, then both  $l-m\notin[\frac{1}{2h}]$ and
$l-m-1\notin[\frac{1}{2h}]-1$, and  we derive
\begin{align*}
\lefteqn{\Tail(\widehat{f_x \phi },\tfrac{1}{h}) =
  \sum_{l\notin[\frac{1}{h}]}a_l} \\
&\le
\sum_{m\in[\frac{1}{2h}]} b_m
\Big(
\sum_{k\notin[\frac{1}{2h}]}\!\!\!\!c_k
+
\!\!\sum_{k\notin[\frac{1}{2h}]-1} \!\!\!\!c_k
\Big) 
+
\sum_{m\notin[\frac{1}{2 h}]} \!\!\!\!b_m
\sum_{l\notin[\frac{1}{h}]}(c_{l-m}+c_{l-m-1})\\
& \leq \|b\|_{\ell^1}\Big(
\sum_{k\notin[\frac{1}{2h}]}c_k
+
\sum_{k\notin[\frac{1}{2h}]-1}c_k
\Big) 
+ 2\|c\|_{\ell^1}
\sum_{m\notin[\frac{1}{2h}]}b_m\\
& \leq 2 \|b\|_{\ell^1}  \sum_{k\notin[\frac{1}{2h}-2]}c_k
+ 2\|c\|_{\ell^1}
\sum_{m\notin[\frac{1}{2h}]}b_m.
\end{align*}
In terms of the original functions $f$ and $\phi $ and their tails, this reads as
\begin{equation*}
\Tail(\widehat{f_x\,\varphi},\tfrac{1}{h}) \leq 2
\|\widehat{f}\|_{W(\mathcal{M},\ell^1)}
\Tail(\widehat{\varphi},\tfrac{1}{2h}-2) + 2
\|\widehat{\varphi}\|_{W(\mathcal{C},\ell^1)} \Tail _\cM (\widehat{f},\tfrac{1}{2h}),
\end{equation*}
and this is the assertion in Proposition \ref{lemma:22}.
\end{proof}

The above proof is in the spirit of convolution estimates for  Wiener
amalgam norms  \cite{Feichtinger00,GroechenigBook,Heil}, but is formulated for
tail estimates. 

We  prove Theorem~ \ref{tm:tails only000} in the slightly more general context of $\widehat{f}\in W(\mathcal{M},\ell^1)$. 
\begin{tm}[STFT tail estimates]\label{tm:tails onlymeas}
  Let $1/h\in 4\mathbb N$ and $1/\eta\in2\N$.
  If $\varphi,\, \widehat{\varphi}\in W(\mathcal{C},\ell^1)$  and
  $\widehat{f}\in W(\mathcal{M},\ell^1)$,  then 
\begin{align*}
E^N_h(\mathcal{V}_\varphi;f)
 \le
\ch h \|f\|_\infty \Tail(\varphi,\tfrac{1}{\eta})  &+   2
 \|\widehat{f}\|_{W(\mathcal{M},\ell^1)}
 \Tail _\cM (\widehat{\varphi},\tfrac{1}{2h}-2)\\
&  + 2  \|\widehat{\varphi}\|_{W(\mathcal{C},\ell^1)}\Tail(\widehat{f},\tfrac{1}{2h}) .
\end{align*}
\end{tm}
\begin{proof}
As $E^N_h(\mathcal{V}_\varphi;f) = \sup_{x\in\mathbb{R}}
E^N_h(\mathcal{F};f_x\varphi)$, we apply 
Theorem \ref{tm:Nyquist}  to $f_x\,\varphi$ and obtain
\begin{equation*}
 E^N_h(\mathcal{F};f_x\,\varphi) \leq \ch h \Tail(f_x\,\varphi,\tfrac{1}{\eta}) + \Tail(\widehat{f_x\,\varphi},\frac{1}{h}).
\end{equation*}
Applying  uniform tail estimates in Lemma \ref{lemma:11} and Proposition
\ref{lemma:22} conclude the proof. 
\end{proof}
The  weaker statement of Theorem~ \ref{tm:tails only000} with $\hat f
\in W(\mathcal{C}, \ell ^1)$ 
follows from the embedding inequality~\eqref{eq:emb1}. 

Similar to Corollary  \ref{thm:general_stft_weighted_tails} we can
formulate a version for $\hat f \in W(\mathcal{M}, \ell^1_w)$.
 \begin{cor}
\label{thm:general_stft_weighted_tails_measure}
If $\varphi\in W(\mathcal{C},\ell^1_v)$, $\widehat{\varphi}\in W(\mathcal{C},\ell^1_w)$, and $\widehat{f}\in W(\mathcal{M},\ell^1_w)$ for weights  $v$ and $w$,
and $1/h\in 4\mathbb N$ with $1/\eta\in 2\N$,
then 
  $$
E^N_h(\mathcal{V}_\varphi;f)
\le
\ch h \|f\|_\infty \,\|\varphi\|_{W(\mathcal{C},\ell^1_v)}  \frac 1 {v(\frac{1}{2\eta})}
+
4\, \|\widehat f\|_{W(\mathcal{M},\ell^1_w)}
      \|\widehat\varphi\|_{W(\mathcal{C},\ell^1_w)} \frac 1 {w\big(\frac{1}{4 h}-1\big)} \,.
    $$
\end{cor}   
This follows from Theorem \ref{tm:tails onlymeas}.

\subsection{Submultiplicative weights -- proof of Theorem \ref{tm:1}}
\label{sec:ptm1}

\begin{lem}\label{lemma:2222}
Let $w$ be submultiplicative. If $\widehat{\varphi}\in
W(\mathcal{C},\ell^1_w)$ and  $\widehat{f}\in W(\mathcal{M},\ell^1_w)$, then 
\begin{equation*}
\big\|\widehat{f_x\,\varphi}\big\|_{W(\mathcal{C},\ell_w^1)} \leq \left(1+w(1)\right)\,\|\widehat{f}\|_{W(\mathcal{M},\ell^1_w)}\, \|\widehat{\varphi}\|_{W(\mathcal{C},\ell^1_w)}.
\end{equation*}
\end{lem} 
This statement is part of the literature about  convolution relations
of amalgam spaces, and can be found
in ~\cite{Feichtinger00,Heil}, where the proofs are carried out for an
equivalent norm on $W(\cM , \ell ^1_w)$. To offer some insight where
the submultiplicativity of $w$ is used, we describe the changes in the
proof of Proposition~\ref{lemma:22}. For $a_l$, $b_m$, and $c_k$ as in that proof, we have 
\begin{align*}
  \big\|\widehat{f_x\,\varphi}\big\|_{W(\mathcal{C},\ell_w^1)} &= \sum  _{l\in
   \bZ} a_l w(l) \leq \sum  _{l\in
   \bZ} \sum _{m\in \bZ } b_m (c_{l-m} + c_{l-m-1}) w(l)   \, .
\end{align*}
The submultiplicativity is used in the form $w(l) \leq w(m) w(l-m)$
and $w(l) \leq w(m) w(l-m-1) w(1)$. Summing over $l$ and $m$ and
identifying $\|b\|_{\ell ^1_w} = \|\hat
f\|_{W(\mathcal{M},\ell_w^1)}$ and $\|c\|_{\ell _w^1} =  \|\hat
\varphi\|_{W(\mathcal{C},\ell_w^1)}$ then implies the statement.

The generalization of Theorem \ref{tm:1} reads as follows: 
\begin{tm}[STFT norm estimates]\label{tm:1meas}
   Let $1/h,1/\eta\in 2\N$. 
  If $\varphi\in W(\mathcal{C},\ell^1_v)$, $\widehat{\varphi}\in W(\mathcal{C},\ell^1_w)$, and $\widehat{f}\in W(\mathcal{M},\ell^1_w)$
for a submultiplicative weight $w$
  , then 
\begin{align*}
E^N_h(\mathcal{V}_\varphi;f)
\, \leq \,
  \ch h \|f\|_\infty \,\|\varphi\|_{W(\mathcal{C},\ell^1_v)} \frac{1}{v(\frac{1}{2\eta})} + \|\widehat{f}\|_{W(\mathcal{M},\ell^1_w)}\,\|\widehat{\varphi}\|_{W(\mathcal{C},\ell^1_w)}\frac{1+ w(1)}{w(\frac{1}{2h})}\,.
\end{align*}
\end{tm}

\begin{proof}
Corollary \ref{tm:Nyquist2} yields 
\begin{equation*}
E^N_h(\mathcal{F};f_x\,\varphi) \leq \ch h \frac{\|f_x\,\varphi\|_{W(\mathcal{C},\ell^1_v)}}{v(\frac{1}{2\eta})}+\frac{\|\widehat{f_x\,\varphi}\|_{W(\mathcal{C},\ell^1_w)}}{w(\frac{1}{2h})}. 
\end{equation*}
By the same argument as in the proof of Lemma \ref{lemma:11} we obtain
$\|f_x\,\varphi\|_{W(\mathcal{C},\ell^1_v)}\leq
\|\varphi\|_{W(\mathcal{C},\ell^1_v)}\|f\|_\infty$, and  an
application of Lemma \ref{lemma:2222} to the second term leads to the
required estimate.   
\end{proof}

\subsection{Tail estimates for the Gaussian --  proof of Corollary \ref{cor:Gaussian}}\label{sec:tails/norms}
Theorems \ref{tm:tails only000}, \ref{tm:1}, and the Nyquist principle
for the DFT in Theorem \ref{tm:Nyquist} are based on Wiener amalgam
tails and norms. For the Gaussian window these quantities can be
estimated with high accuracy. 
The following elementary estimates are needed for  Corollary
\ref{cor:Gaussian} and for the approximation error in the
numerical simulations.  
\begin{lem}\label{lem:gaussian-tail-norm}
 (a)  The tail of the Gaussian $\varphi (t) = e^{-\pi t^2}$ is majorized by 
  \begin{equation}\label{eq:tail Fourier etc}
    \Tail(\varphi,L) \leq \frac{2}{1-e^{-\pi (L+1)}} e^{-\pi L^2/4} \leq 3 e^{-\pi L^2/4} .
  \end{equation}
We obtain the following estimates for the tails of $\widehat{f_x\varphi}$.
  \begin{itemize}
\item[(i)] If $f(t)=e^{-\pi t^2}$, then 
\begin{equation}\label{eq:tail Gaussian with Gaussian}
\Tail(\widehat{f_x\,\varphi},L) \leq \frac{\sqrt{2}}{1-e^{-\frac{\pi}{2}(L+1)}} e^{-\frac \pi 2 x^2}e^{-\frac {\pi} 8 L^2}.
\end{equation}
\item[(ii)] If  $f(t)=e^{2\pi\mathrm{i}rt}$   and $0\leq r\leq L/2$, then 
\begin{equation}\label{eq:pure freq}
\Tail(\widehat{f_x\,\varphi},L) \leq
\frac{2e^{-\pi(\frac{L}{2}-r)^2}}{1-e^{-\pi(L-2r+1)}}  .
\end{equation}

\item[(iii)] If  $f(t)=e^{2\pi \mathrm{i} r t^2}$ and $0\leq 2r|x|\leq L/2$, then  
\begin{equation}\label{eq:tail chirp}
\Tail(\widehat{f_x\,\varphi},L) \leq
\frac{2}{(1+4r^2)^{1/4}} \frac{e^{-\frac{\pi}{1+4r^2}
    (\frac{L}{2}-2r|x|)^2}}{1-e^{-\frac{\pi}{1+4r^2}(L-4r|x| +1)}} \, .
\end{equation}
\end{itemize}

 (b) The Wiener amalgam norm of the Gaussian $\widehat{\varphi}=\varphi$ with respect to a submultiplicative weight $w$ is bounded by
\begin{equation}\label{eq:Gaussian WA norm}
\|\widehat{\varphi}\|_{W(\mathcal{C},\ell^1_{w})} \leq 2\big(1+w(1)\big)\,e^{\frac{(\log w(1))^2}{4\pi}}.
\end{equation}
\end{lem}
 
\begin{proof}
(a)
  We obtain the tail estimates  \eqref{eq:tail Fourier etc} 
  --
  (\ref{eq:tail chirp}) by majorizing Gaussian sums  by   geometric series. The basic inequality is
\begin{equation}\label{eq:geombound}
      \sum_{l \geq M} e^{-\alpha (l-r)^2} \leq \frac {e^{-\alpha (M-r)^2}}{1- e^{-\alpha (2 M - 2r +1)}}, \qquad\alpha>0,\; M > r - \tfrac 1 2\,.
    \end{equation}
 To see this set $s_l = {e^{-\alpha (l-r)^2}}$.  Then
    $$
      \frac{s_{l+1}}{s_l} = e^{-\alpha(2l - 2 r +1)} \leq e^{-\alpha(2M - 2 r +1)} =: q <1
    $$
    and
    $$
       \sum_{l \geq M} e^{-\alpha (l-r)^2} \leq e^{-\alpha (M-r)^2} \sum_{l=0}^\infty q^k =\frac {e^{-\alpha (M-r)^2}}{1- e^{-\alpha (2 M - 2r +1)}}\,.
    $$  
    To obtain (\ref{eq:tail Fourier etc}) we use the monotonicity of $\varphi$ to establish
    $
\Tail(\varphi,L)=\sum_{|l| \geq L/2}|\varphi(l)| 
$.
An application of \eqref{eq:geombound}  for $r=0$, $\alpha=\pi$, and
$M=L/2$   and $2 ({1-e^{-\pi (L+1)}})^{-1} \leq 3 $ then imply (\ref{eq:tail Fourier etc}).

The application of (\ref{eq:geombound}) to the estimation of the tails 
$\sum_{l \in \Z \setminus [L]} \sup_{\xi \in [l,l+1]}
|\widehat{f_x\varphi} (\xi)|$ in   (\ref{eq:tail Gaussian with
  Gaussian}) -- (\ref{eq:tail chirp}) is straightforward and based on 
the formulas  for  $\mathcal{V}_\varphi f
 (x,\xi)=\widehat{(f_x\varphi)}(\xi)$ in the equations
\eqref{eq:stftgauss}, \eqref{eq:stftcexp},  and
\eqref{eq:stftchirp}. These are Gaussians, and one only needs to
substitute $M=L/2$ and the appropriate values for $r$ and $\alpha $
into \eqref{eq:geombound}. Additionally, 
one has to check monotonicity in the sums defining the tails to handle
the supremum. This is ensured by the assumption in (ii) and (iii). For the verification of (\ref{eq:tail chirp}) one  treats  the case of negative $x$ seperately and reindex the sum.

(b) We split the sum over $\Z$ of the Wiener amalgam norm into
positive and negative integers  and obtain
\begin{align*}
\|\varphi\|_{W(\mathcal{C},\ell^1_{w})}  = \sum_{l=0}^\infty e^{-\pi l^2} w(l) + \sum_{m=1}^\infty e^{-\pi (m-1)^2} w(m) &\leq (1+w(1))\sum_{l=0}^\infty e^{-\pi l^2}w(l)\\
& \leq (1+w(1))\sum_{l=0}^\infty e^{-\pi l^2}w(1)^l.
\end{align*}
The submultiplicativity of $w$ is used when we replace $w$ by the
exponential weight $\tilde{w}(l) = e^{l \log w(1)}$, since $w(l) \leq
w(1)^l = \tilde{w}(l)$. 
By writing $c=\frac{\log w(1)}{2\pi}$ and completing the square  $\pi(l-c)^2 
=
\pi l^2-l \log w(1)+\frac{(\log w(1))^2}{4\pi}$,
 we obtain 
$$
\sum_{\ell=0}^\infty e^{-\pi(\ell-c)^2} = 
\sum_{l=0}^\infty e^{-\pi l^2}w(1)^l
e^{-\pi c^2}.
$$
The elementary integral text  leads to
\begin{align*}
\sum_{l=0}^\infty e^{-\pi l^2} w(1)^l &= e^{\pi c^2}
 \sum_{\ell=0}^\infty e^{-\pi(\ell-c)^2}\leq e^{\pi
c^2}\Big( 1+\int_{-\infty}^\infty e^{-\pi x^2}\mathrm{d}x\Big) =  2 \,
                                        e^{\pi c^2} \, . 
\end{align*}
The combination of these inequalities yields \eqref{eq:Gaussian WA
  norm}. 
\end{proof}

The tail and norm estimates \eqref{eq:tail Fourier etc} and \eqref{eq:Gaussian WA norm} are used to verify Corollary \ref{cor:Gaussian}.
\begin{proof}[Proof of Corollary \ref{cor:Gaussian}] Again, we prove
  the corollary  for the more general case $\hat f \in W(\mathcal{M}, \ell^1_w)$. 
Theorem \ref{tm:Nyquist} leads to
\begin{equation*}
E^N_h(\mathcal{F};f_x\,\varphi) \leq \Tail(f_x\,\varphi,\tfrac{1}{\eta}) + \Tail(\widehat{f_x\,\varphi},\tfrac{1}{h}).
\end{equation*}
Again \eqref{eq:tail Fourier etc} yields $\Tail(f_x\,\varphi,\frac{1}{\eta})  \leq 3 \|f\|_\infty e^{-\pi (2\eta)^{-2}}$. The second tail is majorized by the Wiener amalgam norm and, applying Lemma \ref{lemma:2222} and \eqref{eq:Gaussian WA norm}, we obtain
\begin{align*}
\Tail(\widehat{f_x\,\varphi},\tfrac{1}{h}) &\leq \frac{\|\widehat{f_x\,\varphi}\|_{W(\mathcal{C},\ell^1_w)}}{w(\frac{1}{2h})}\\
& \leq \frac{1+w(1)}{w(\frac{1}{2h})}\,\|\widehat{f}\|_{W(\mathcal{M},\ell^1_w)}\, \|\widehat{\varphi}\|_{W(\mathcal{C},\ell^1_w)}\\
& \leq 2\frac{\left(1+w(1)\right)^2}{w(\frac{1}{2h})}\,e^{\frac{(\log
  w(1))^2}{4\pi}} \, \|\widehat{f}\|_{W(\mathcal{M},\ell^1_w)}\,.
\end{align*}
This implies the assertion of Corollary \ref{cor:Gaussian}.
\end{proof}

\subsection{Proof of  Proposition \ref{prop:random ester}}
\label{sec:prand}

\begin{proof}[Proof of Proposition \ref{prop:random ester}]
In Proposition \ref{prop:random ester}, the  samples $f^\varepsilon(t)=f(t)+\epsilon Z(t)$ are  distorted by a stationary centered Gaussian process $Z$ with covariance kernel $\mathbb{E}\bigl[ Z(s)\overline{Z(t)} \bigr]
=
\kappa(s-t)$. 
Define 
\begin{equation*}
A:=\max_{1\leq l\leq M} \max_{j\in[N]} |Z(jh+x_l)|.
\end{equation*}
For fixed $l\in\{1,\dots,M\}$ and $k\in[N]$, we write
\begin{align*}
\Big| \mathcal{V}_\varphi f (x_l,k\eta) - h \sum_{j\in[N]} f^\varepsilon(jh+x_l)\varphi(jh) e^{-2\pi\mathrm{i}\frac{kj}{N}}  \Big| &\leq 
E^N_h(\mathcal{V}_\varphi;f) +   \epsilon A h \sum_{j\in[N]} |\varphi(jh)|\\
& \leq E^N_h(\mathcal{V}_\varphi;f) +   \epsilon A \|\varphi\|_{W(\mathcal{C},\ell^1)}.
\end{align*}
For every $j,l$ stationarity implies that $Z(jh+x_l)$ is a centered
Gaussian random variable with variance $\kappa(0)$. We estimate the maximum
by the sum and apply the union bound to obtain  
\begin{equation}\label{eq:prob est}
\mathbb{P}
(
A>u
)
\le NM \mathbb{P} (Z(t) > u) \leq 
2NM
\exp\Big(
-\frac{u^2}
{2\kappa(0)}
\Big).
\end{equation}
Choosing $u
=
\sqrt{
2\kappa(0)\log\frac{2NM}{\delta}
}$ leads to $\frac{u^2}
{2\kappa(0)} = \log\tfrac{2NM}{\delta}$, 
so that \eqref{eq:prob est} turns into
\begin{equation*}
\mathbb{P}
(
A>u
)
\le 
2NM
 \exp\big(-\log\tfrac{2NM}{\delta}\big)= \delta.
\end{equation*}
Hence, $A\leq  u$ for all pairs $(k,l)$ with probability at least $1-\delta$.
\end{proof}

\section{Conclusion}\label{sec:concl}

We derived uniform error bounds for the  approximation of the
short-time Fourier transform  from finitely many samples with
FFT-based computations. These bounds are conveniently formulated with
Wiener-amalgam norms  in  Theorems 2.3 and 2.4. The estimates 
hold uniformly over all shifts and all frequencies below the Nyquist
threshold and show explicitly how the error depends on the sampling
step $h$, the FFT length $N$, the frequency step $\eta=1/(hN)$, and the window
$\varphi$. The estimates provide explicit accuracy-versus-cost
information and show that sample perturbations enter linearly. 

The Nyquist principle separates truncation that is  governed by the
observation length $hN$, from aliasing that is  governed by frequency
content beyond the Nyquist threshold. The resulting error estimate
gives quantitative guidance for how to tune the grid parameters  $h$
and $\eta$  when both are adjustable, and for
choosing $N$ and the window when $h$ is fixed.   

An important insight comes for the comparison of different windows:
whereas 
compactly supported windows have vanishing  truncation term, their
finite smoothness leads to a saturation of the aliasing term. 
By contrast, as shown in Figure \ref{fig:spec 
  Gaussian}, the rapid Fourier  decay of the Gaussian window
may  compensate for its noncompact support provided that the signal is sufficiently smooth. This effect  often  leads
to smaller  errors 
than for standard compactly supported windows.

\bibliographystyle{abbrv}

\begin{thebibliography}{99}
\bibitem{Briggs}
W.~L.~Briggs, V.~E.~Henson.
\newblock The DFT: An owner's manual for the discrete Fourier transform.
\newblock Society for Industrial and Applied Mathematics (SIAM), Philadelphia, PA, 1995.


\bibitem{BuHiSte05}
P.~L. Butzer, J.~R. Higgins, and R.~L. Stens.
\newblock Classical and approximate sampling theorems: studies in the
  {$L^P(\Bbb R)$} and the uniform norm.
\newblock {\em J. Approx. Theory}, 137(2):250--263, 2005.



\bibitem{FFT}
J.~W.~Cooley, J.~W.~Tukey.
\newblock An algorithm for the machine calculation of complex Fourier series.
\newblock {\em Math.~Comput.}, 19(90):297-301, 1965.

\bibitem{Daubechies90}
I.~Daubechies.
\newblock The wavelet transform, time-frequency localization and signal analysis.
\newblock {\em IEEE Trans.~Inform.~Theory}, 36(5), 961-1005, 1990.

\bibitem{DEGK25}
M.~D\"orfler, M.~Ehler, K.~Gr\"ochenig, A.~Klotz.
\newblock Approximation of the short-time Fourier transform.
\newblock {\em IEEE International Conference on Sampling Theory and Applications (SampTA)}, https://doi.org/10.1109/SampTA64769.2025.11133559, 2025. 

\bibitem{EhlerGrochenigKlotz}
M.~Ehler, K.~Gr\"ochenig, A.~Klotz.
\newblock Quantitative estimates: how well does the discrete Fourier transform approximate the Fourier transform on $\mathbb{R}$?
\newblock {\em SIAM Rev.} 68(1):93-123, 2026.

\bibitem{Epstein}
C.~L.~Epstein.
\newblock How well does the finite Fourier transform approximate the Fourier transform?
\newblock {\em Comm. Pure Appl. Math.}, 58:1421-1435, 2005.

\bibitem{Feichtinger00}
H.~G.~Feichtinger.
\newblock Banach convolution algebras of {W}iener type.
\newblock Functions, series, operators, {V}ol. {I}, {II} ({B}udapest, 1980), vol.~35 of
 Colloq. Math. Soc. J\'{a}nos Bolyai, North-Holland, Amsterdam, 1983, 509-524.

 \bibitem{feichtinger-strohmer98}
H.~G. Feichtinger and T.~Strohmer, editors.
\newblock {\em Gabor analysis and algorithms: theory and applications}.
\newblock Birkh\"auser Boston, Boston, MA, 1998.

\bibitem{advances03}
H.~G. Feichtinger and T.~Strohmer, editors.
\newblock {\em Advances in {G}abor analysis}.
\newblock Applied and Numerical Harmonic Analysis. Birkh\"auser Boston Inc.,
  Boston, MA, 2003.


\bibitem{Feichtinger2}
H.~G.~Feichtinger, T.~Werther. 
\newblock Robustness of regular sampling in {S}obolev algebras.
\newblock Sampling, wavelets, and tomography, Appl. Numer. Harmon. Anal., Birkh\"{a}user Boston, Boston, MA, 2004, 83-113.


\bibitem{Fournier}
J.~J.~F. Fournier, J.~Stewart.
\newblock Amalgams of {$L^p$} and {$l^q$}.
\newblock {\em Bull. Amer. Math. Soc.}, 13, 1-21, 1985.

\bibitem{FFT0}
M.~Frigo, S.~Johnson.
\newblock The design and implementation of FFTW3.
\newblock {\em Proceedings of the IEEE}, 93:216--231, 2005.

\bibitem{Gabor46}
D.~Gabor.
\newblock Theory of communication. Part 1: The analysis of information.
\newblock {\em Journal of the Institution of Electrical Engineers}-part III: radio and communication engineering, 93(26):429-441, 1946.

\bibitem{gelfand-vilenkin}
I.~M. Gel{'}fand and N.~Y. Vilenkin.
\newblock {\em Generalized functions. {V}ol. 4}.
\newblock Academic Press [Harcourt Brace Jovanovich Publishers], New York, 1964
  [1977].
\newblock Applications of harmonic analysis. Translated from the Russian by
  Amiel Feinstein.

\bibitem{Grafakos}
L.~Grafakos.
\newblock {\em Classical and {M}odern {F}ourier {A}nalysis}.
\newblock Pearson Education, Upper Saddle River, NJ, 2004.


\bibitem{GroechenigBook}
K. Gr\"ochenig.
\newblock Foundations of Time-Frequency Analysis.
\newblock Birkh\"auser, Applied and Numerical Harmonic Analysis, 2001.

\bibitem{gro99}
K.~Gr\"{o}chenig.
\newblock An uncertainty principle related to the {P}oisson summation formula.
\newblock  {\em  Studia Math.}, 121 (1996), pp.~87--104.

\bibitem{harris}
F.~J.~Harris.
\newblock On the Use of Windows for Harmonic Analysis with the Discrete Fourier Transform.
\newblock {\em Proc. IEEE}, 66(1):51--83, 1978.


\bibitem{Heil}
C.~Heil.
\newblock An introduction to weighted Wiener amalgams.
 \newblock In: Krishna, M., Radha, R. and Thangavelu, S., Eds., Wavelets and Their Applications, Allied Publishers, New Delhi, 183-216, 2003.


\bibitem{Higgins96}
J.~R. Higgins.
\newblock {\em Sampling theory in {Fourier} and signal analysis: foundations}.
\newblock Oxford: Clarendon Press, 1996.


 
 \bibitem{Janssen1}
A.~J.~E.~M.~Janssen.
\newblock From continuous to discrete Weyl-Heisenberg frames through sampling.
\newblock {\em J. Fourier Anal. Appl.}, 3:583-596, 1997.
 
\bibitem{JanssenSondergaard}
A.~J.~E.~M.~Janssen, P.~L.~Sondergaard.
\newblock Iterative algorithms to approximate canonical Gabor windows: computational aspects.
\newblock {\em J. Fourier Anal. Appl.}, 13:211-241, 2007.

\bibitem{Kaiblinger1}
N.~Kaiblinger.
\newblock Approximation of the Fourier transform and the dual Gabor window. 
\newblock {\em  J. Fourier Anal. Appl.}, 11:25-42, 2005.


\bibitem{Keiner 2}
J.~Keiner, S.~Kunis, D.~Potts.
\newblock Using NFFT3 - a software library for various nonequispaced fast Fourier transforms.
\newblock {ACM Trans. Math. Software}, 36:19, 1-30, 2009.

\bibitem{Oezhan}
{\sc O. \"{O}zhan},
\textit{Basic Transforms for Electrical Engineering},
Springer Nature, Cham, Switzerland, 2022.


\bibitem{TascheBook}
{\sc G.~Plonka, D.~Potts, G.~Steidl, and M.~Tasche}, {\em Numerical {F}ourier
  analysis}, Applied and Numerical Harmonic Analysis, Birkh\"{a}user/Springer,
  Cham, 2018.

\bibitem{Potts 0}
D.~Potts, M.~Tasche. 
\newblock Uniform error estimates for nonequispaced fast Fourier transforms.
\newblock {Sampl. Theory Signal Process. Data Anal.}, 19(17):1-42, 2021.

\bibitem{Potts 1}
D.~Potts, M.~Tasche. 
\newblock Computation of the Fourier transform for a continuous integrable function via NFFT.
\newblock  Front. Appl. Math. Stat. (Section: Mathematics of Computation and Data Science), 12:1915887, 

\bibitem{qian1996joint}
{\sc S ~Qian and D.~Chen},
\textit{Joint Time-Frequency Analysis: Methods and Applications},
Prentice Hall PTR, Upper Saddle River, NJ, 1996.


\bibitem{Quatieri}
T.~F.~Quatieri.
\newblock Discrete-Time Speech Signal Processing: Principles and Practice.
\newblock Prentice-Hall, 2001.


\bibitem{Smith}
J.~O.~Smith.
\newblock Spectral Audio Signal Processing.
\newblock W3K Publishing, 2008.



\bibitem{Sondergaard3}
P.~L.~Sondergaard.
\newblock Gabor frames by sampling and periodization.
\newblock {\em Adv.~Comput.~Math.}, 27:355-373, 2007.

\bibitem{ltfat}
P.~L. S{\o}ndergaard, B.~Torr\'esani, and P.~Balazs.
\newblock {The Linear Time Frequency Analysis Toolbox}.
\newblock {\em International Journal of Wavelets, Multiresolution Analysis and
  In\ formation Processing}, 10(4), 2012.



\bibitem{Stenger}
F.~Stenger.
\newblock Numerical methods based on sinc and analytic functions.
\newblock Springer Series in Computational Mathematics, vol. 20, Springer-Verlag, New York, 1993.

\bibitem{Strohmer1}
T.~Strohmer.
\newblock Rates of convergence for the approximation of dual shift-invariant systems in $\ell^2(\Z)$.
\newblock {\em J.~Fourier Anal.~Appl.}, 5:599-615, 1999.

\bibitem{Strohmer2}
T.~Strohmer.
\newblock Numerical algorithms for discrete Gabor expansions.
\newblock Birkh\"auser Boston, Gabor analysis and algorithms, 267-294, 1998.



\end{thebibliography}

\end{document}